\documentclass[11pt]{amsart}
\usepackage[margin=1in]{geometry}
\usepackage[T1]{fontenc}
\usepackage{lmodern}
\usepackage{amsmath,amssymb,mathtools,microtype,needspace}
\usepackage{xcolor}
\usepackage[colorlinks=true,allcolors=blue]{hyperref}
\newtheorem{theorem}{Theorem}[section]
\newtheorem{proposition}[theorem]{Proposition}
\newtheorem{lemma}[theorem]{Lemma}
\newtheorem{corollary}[theorem]{Corollary}
\newtheorem{conjecture}[theorem]{Conjecture}
\theoremstyle{definition}
\newtheorem{remark}[theorem]{Remark}
\newtheorem{example}[theorem]{Example}
\theoremstyle{plain}
\newcommand{\E}{\mathbb E}
\newcommand{\Dir}{\operatorname{Dir}}
\newcommand{\rise}[2]{{{#1}^{\overline{#2}}}}
\newcommand{\ind}{\mathbf1}
\DeclareMathOperator{\diag}{diag}
\title[Duality and exact reduction]{Duality and Exact Reduction\\for Twisted Burnside Processes}
\author{Ivan Z. Feng}
\address{Department of Mathematics, University of Southern California, Los Angeles, CA 90089-2532, USA}
\email{ifeng@usc.edu}
\hypersetup{pdftitle={Duality and Exact Reduction for Twisted Burnside Processes},pdfauthor={Ivan Z. Feng}}
\date{December 31, 2026}
\begin{document}
\raggedbottom
\begin{abstract}
We extend the primal--dual framework for Burnside processes to finite two-component Gibbs samplers. We characterize when a partition reduces a Gibbs sampler without losing information. A partition preserves the dual kernel if and only if it preserves the one-step total variation distance to stationarity for every initial law. Under either condition, the block chain and the stationary law determine the original transition probabilities. The coarsest such partition groups states with identical conditional laws of the other component. For cut-and-paste chains with independent recoloring rows and positive one-site transition probabilities, we characterize reversibility at every word length and identify which Dirichlet recolorings arise from twists of the coordinate-permutation action. Finally, we apply our framework to the commuting chain by grouping elements with the same centralizer. On finite CA groups, the total variation mixing time is comparable to the relaxation time, proving the uniform form of Rahmani's conjecture.
\end{abstract}
\maketitle
\setcounter{tocdepth}{3}
\begingroup
\hypersetup{linktoc=page}
\makeatletter
\renewcommand{\l@section}{\@tocline{1}{7pt}{1pc}{}{\bfseries}}
\renewcommand{\l@subsection}{\@tocline{2}{1pt}{2.5pc}{5pc}{}}
\renewcommand{\l@subsubsection}{\@tocline{3}{0pt}{4pc}{7pc}{}}
\makeatother
\tableofcontents
\endgroup
\clearpage
\abovedisplayskip=.35\baselineskip plus .35\baselineskip minus 0.9pt
\belowdisplayskip=\abovedisplayskip
\section{Introduction}
Place \(n\) indistinguishable balls in \(k\) labeled boxes. A Bose--Einstein configuration is specified by its \emph{occupancy vector} \((i_1,\ldots,i_k)\), where \(i_a\) counts the balls in box \(a\). These vectors are the weak compositions of \(n\) into \(k\) parts. Arranging \(n\) stars and \(k-1\) bars gives \(\left(\!\binom{k}{n}\!\right)=\binom{n+k-1}{n}\) such configurations, the multiset case of the twelvefold way \cite[Section~1.9]{Stanley}. To sample a configuration, temporarily number the balls and give ball \(r\) color \(x_r=a\) if it lies in box \(a\in[k]=\{1,\ldots,k\}\). The resulting word \(x=(x_1,\ldots,x_n)\) lies in \([k]^n\). Renumbering the balls permutes the coordinates, so the words with a given occupancy vector form one orbit. From \(x\), the Bose--Einstein chain chooses a uniform coordinate permutation fixing \(x\), then assigns each cycle an independent uniform color.

In 1993 Jerrum proposed this rule to sample orbits uniformly when \(G\le S_n\) permutes the coordinates of words. Jerrum proved that all orbits have equal stationary mass and, for \(G=S_n\) and two colors, bounded the mixing time from every word \cite[Theorem~2.1 and Proposition~3.1]{Jerrum93}. In 2002 Goldberg and Jerrum attributed to Peter Cameron the observation that the same construction applies to any finite group action \cite[Section~2, after Lemma~2]{GoldbergJerrum02}. In 2005 Diaconis described the general rule and applied it to \(S_n\curvearrowright[k]^n\). With all balls initially in one box, the word and its occupancy vector have the same total variation distance to stationarity at every step. By studying the latter, Diaconis showed that for fixed \(k\) the mixing time from this start is bounded independently of \(n\). Diaconis called the study of this example ``a prelude to more substantial studies'' \cite[Section~1, Theorem~1 and pp.~412, 414]{Diaconis05}.

This reduction replaces \(k^n\) words by \(\binom{n+k-1}{n}\) occupancy vectors. Diaconis's initial word, however, is the only word in its orbit. When does a reduction preserve the distance to stationarity from every start? To answer this question, we separate what a theorem truly needs from what the model merely provides. This principle guides the entire paper.

We consider two generalizations of the Bose--Einstein model. In the first, an arbitrary finite group \(G\) acts on a finite set \(X\). Join \(x\in X\) to \(g\in G\) whenever \(gx=x\). A walk that chooses a uniform neighbor at each step gives the ordinary Burnside process (the primal chain) on its visits to \(X\) and the dual chain on its visits to group elements with a fixed point.\footnote{For coordinate permutations, Jerrum gave both chains and called the group chain the dual \cite[Section~2, Theorems~2.1--2.2]{Jerrum93}. Goldberg and Jerrum use the opposite convention \cite[Section~2, footnote~4]{GoldbergJerrum02}.} In \emph{The Dual Burnside Process} (2026), the author developed a primal--dual framework for arbitrary finite group actions. The chains have the same nonzero eigenvalues with multiplicities, and their worst-case total-variation mixing times differ by at most one step \cite[Theorems~3.7 and~3.16]{Dual}. We can go one step further by weighting the edges of this graph. Much as the Tsetlin library chooses a book to move to the front, a weighted random walk chooses an incident edge with probability proportional to its weight \cite[Section~9.1]{LP}. Assign each edge \((x,g)\) weight \(v(x)w(g)\), where \(v,w>0\). Each two-step move \(x\to g\to x'\) then constitutes one step of the twisted Burnside process introduced by Diaconis and Zhong \cite[Section~4]{DZ}. We also allow zero weights, provided at least one edge has positive weight. More generally, let \(Y\) be any finite set and \(\mu\) any joint law on \(X\times Y\). Join \(x\) to \(y\) whenever \(\mu(x,y)>0\), assigning the edge weight \(\mu(x,y)\). Choosing neighbors by weight now alternates the conditional laws of \(Y_0\) given \(X_0\) and \(X_0\) given \(Y_0\), where \((X_0,Y_0)\sim\mu\). This is the two-component Gibbs sampler of Section~\ref{core-sec:joint}.

The second generalization concerns how we recolor the balls. For \(S_n\curvearrowright[k]^n\), take \(v\equiv1\) and \(w(g)=\theta^{c(g)}\), where \(\theta>0\) and \(c(g)\) counts the cycles of \(g\). By matching the rising factorials in the cycle sums with those in Dirichlet moments, Feng and Paguyo \cite[Proposition~4.2 and Remark~4.4]{FP} identified the twisted Bose--Einstein chain with Crane's symmetric Dirichlet cut-and-paste chain \cite[Example~1.7, (1.8)]{Crane}. At each step draw a fresh matrix \(S\) with independent \(\Dir(\theta/k,\ldots,\theta/k)\) rows. Given \(S\), recolor the balls independently, sending color \(a\) to color \(b\) with probability \(S_{ab}\). We can go one step further by taking independent rows \(S_{a,\cdot}\sim\Dir(\alpha_{a1},\ldots,\alpha_{ak})\) with arbitrary positive parameters. Lin \cite[Example~2.3 and Proposition~2.4]{Lin} introduced the \emph{weighted Burnside process} and showed that it admits this representation. More generally, allowing any fixed law on stochastic matrices gives the \emph{exchangeable Feller cut-and-paste} (EFCP) chains of Crane and Lalley \cite[Section~1]{CraneLalley}.

In the twisted Bose--Einstein chain \(K_n\), the first \(m\) balls evolve as if we had started with only \(m\) balls. This is \emph{consistency}. Renumbering preserves transition probabilities, \(K_n(\sigma x,\sigma y)=K_n(x,y)\) for \(\sigma\in S_n\). This is \emph{exchangeability}. Together these properties characterize discrete-time cut-and-paste chains on \(k\)-colorings of \(\mathbb N\) \cite[Section~1, (A)--(B), and Theorem~1.1]{Crane}. By exchangeability we can renumber any \(m\) balls as the first \(m\), then apply consistency to obtain \(K_m\) \eqref{eq:coordinate-restriction}. Diaconis calls the ordinary binary chain \emph{superlumpable} for this reason \cite[Lecture~3, 34:45--35:55]{DiaconisLectures}. Lin \cite[Definition~1.1 and Theorem~1.2]{Lin} formalizes this property as \emph{super-lumping} and shows that it alone implies the random matrix representation, hence exchangeability, even for countably many colors.

In the Bose--Einstein chain, forgetting ball numbers identifies \(112\) with \(121\) (orbit lumping), while forgetting color names identifies \(112\) with \(221\) (stabilizer lumping). Which reduction lets us recover the transition law? Let \(K,Q\) be the Gibbs kernels on the marginal supports of \(\mu\). A lumping of \(K\) is \emph{exact} if sampling from stationarity within the destination block recovers \(K^t\) after \(t\) block steps for every \(t\ge1\). We show in Theorem~\ref{prop:core-exact-reduction} that a lumping is exact iff replacing \(X_0\) by its block leaves \(Q\) unchanged, or equivalently iff the lumping preserves one-step total variation (TV) distance to stationarity from every initial law. In the coarsest exact lumping,
\[
 x,x'\text{ belong to the same block}\quad\iff\quad
 \mathcal L(Y_0\mid X_0=x)=\mathcal L(Y_0\mid X_0=x').
\]
If both time reversals lump strongly, stationary block averages of a duality \(KJ=JQ^\top\) give a duality on the blocks. If both reductions are exact, these averages determine \(K^tJ\) for \(t\ge1\) (Corollary~\ref{cor:paired-reduction}).

For the ordinary Burnside process, stabilizer and fixed-set lumping preserve total variation distance to stationarity from each state at every positive time \cite[Theorem~3.40]{Dual}. For twisted Burnside processes, even with zero weights, an exact reduction can merge two active points iff the same positive-weight group elements fix them (Proposition~\ref{prop:weighted-reduction}). Thus the coarsest exact reduction of the twisted Bose--Einstein chain forgets color names (Corollary~\ref{cor:ewens-quotients}). In particular, histogram lumping need not be exact, since \(112\) and \(121\) have the same histogram but different stabilizers. The coarsest exact reduction of the histogram chain itself sorts the counts in decreasing order (Corollary~\ref{cor:sorting}). For \(S_n\curvearrowright[k]^n\) with \(w>0\), the stabilizer quotient has full rank. One step of either chain can be simulated by first choosing a stabilizer class and then drawing the next state using only that class. No smaller intermediate state space suffices (Proposition~\ref{prop:coordinate-rank}).

Which cut-and-paste chains are reversible at every word length? Lin \cite[Theorem~1.4]{Lin} distinguishes three cases for reversible binary families, allowing dependent rows. For \(k\ge2\), suppose \(\E S>0\) entrywise, \(S\) is nonconstant and two balls initially of the same color can receive different colors in one step. For fixed \(n\ge2\), \(K_n\) and its time reversal both admit cut-and-paste representations with independent rows iff \(K_n\) admits such a representation with Dirichlet rows and parameters satisfying \(\sum_b\alpha_{ab}=\sum_b\alpha_{ba}\) for every \(a\) (Theorem~\ref{prop:dirichlet-fixed}). The one-ball chain \(K_1=\E S\) then determines reversibility, the Gibbs property and whether \(K_n\) is a twist for \(S_n\curvearrowright[k]^n\). For independent rows, reversibility at every word length characterizes Dirichlet rows with a symmetric parameter matrix (Corollary~\ref{cor:dirichlet-tests}).

Finally, we apply our framework to the commuting chain \(C\) on a finite group \(G\). From \(x\), the chain moves to a uniformly chosen element of the centralizer \(C_G(x)=\{y\in G:xy=yx\}\) \cite[Section~1.3]{Rahmani22}. For conjugation with unit weights, each conditional draw gives \(C\), so \(K=Q=C^2\). A group \(G\) is a \emph{CA group} if every proper centralizer is abelian \cite[remark after Definition~1]{Rahmani22}. For families of such groups, the uniform form of Rahmani's conjecture \cite[Conjecture~5.1]{Rahmani22} says that TV mixing times stay bounded iff the spectral gaps stay bounded away from zero. Why should a uniform gap suffice? The usual spectral upper bound \cite[Proposition~1.4]{Rahmani22} still contains \(\log(1/\min_x\pi(x))\ge\log|G|\), where \(\pi\) is stationary.

Grouping elements by centralizer gives the coarsest exact reduction of \(C\) and \(C^2\), preserving TV distance from every start at positive times (Corollary~\ref{cor:centralizer-reduction}). We use this reduction to prove the equivalence assuming only that a largest proper centralizer is abelian. In fact, \(t_{\rm mix,C}(\varepsilon)\asymp_\varepsilon\gamma^{-1}\) for \(0<\varepsilon<1/2\), where \(\gamma\) is the absolute spectral gap (Theorem~\ref{thm:uniform-commuting}). For dihedral groups of order \(2n\), \(n\ge3\), eight steps bring every start within \(1/4\) of stationarity in TV, and seven fail for all large \(n\) (Proposition~\ref{prop:dihedral-mixing}).\par
\subsection*{Acknowledgments}
The author thanks Jason Fulman for his comments, feedback, and references, Persi Diaconis for suggesting the connection with statistical sufficiency and for conversations about Markov duality, and J. E. Paguyo and Cristian Giardin\`a for helpful discussions.

The author conceived and wrote this work with the aid of Codex and Overleaf AI Assistant in exploring the literature and possible approaches, articulating his ideas, and checking the proofs.
\section{Main theoretical framework}\label{core-sec:joint}
We compare the two update orders in a Gibbs sampler, characterize exact reduction, then apply both results to weighted group actions.

\subsection{Two-component Gibbs samplers}\label{sec:joint-laws}
We extend the primal--dual framework of \cite{Dual} to arbitrary finite joint laws. We compare the spectra and mixing times of the two Gibbs chains and characterize when reducing one leaves the other unchanged.

\subsubsection{Joint laws and conditional kernels}
Let \((X_0,Y_0)\sim\mu\) on finite \(X\times Y\), with marginals \(\pi_X(x):=\sum_y\mu(x,y)\) and \(\pi_Y(y):=\sum_x\mu(x,y)\). Work on the marginal supports, so \(\pi_X,\pi_Y>0\). In the bipartite graph of Section~1, choosing neighbors by weight gives
\begin{equation}\label{core-eq:conditionals}
B(x,y):=\frac{\mu(x,y)}{\pi_X(x)},\qquad
A(y,x):=\frac{\mu(x,y)}{\pi_Y(y)},\qquad
K:=BA,\quad Q:=AB.
\end{equation}
A Gibbs step \(K\) draws \(y\sim B(x,\cdot)\), then \(x'\sim A(y,\cdot)\). Exchanging \(X,Y\) interchanges \(B,A\) and gives the dual \(Q\). Each edge gives \(\min\{K(x,x),Q(y,y)\}\ge B(x,y)A(y,x)>0\), so both chains are aperiodic. Every path between vertices on the same side decomposes into two-edge Gibbs steps. Thus each chain is irreducible iff the graph is connected.

We represent probability laws by row vectors and real-valued functions by column vectors. For a law \(\nu\) on \(X\) and \(g:Y\to\mathbb R\),
\[
 (\nu B)(y)=\sum_x\nu(x)B(x,y),\qquad
 (Bg)(x)=\sum_y B(x,y)g(y)=\E[g(Y_0)\mid X_0=x].
\]
With \(\Pi_X=\diag(\pi_X)\) and \(\Pi_Y=\diag(\pi_Y)\), \eqref{core-eq:conditionals} gives conditional balance,
\begin{equation}\label{core-eq:balance}
\pi_X(x)B(x,y)=\mu(x,y)=\pi_Y(y)A(y,x),\qquad
\Pi_XB=\mu=A^\top\Pi_Y.
\end{equation}
Thus observing \(x\) updates the prior \(\pi_Y\) to the posterior \(B(x,\cdot)\) by multiplying by the likelihood \(A(\cdot,x)\) and normalizing. Summing \eqref{core-eq:balance} gives \(\pi_Y A=\pi_X,\ \pi_X B=\pi_Y\), hence \(\pi_X K=\pi_X,\ \pi_Y Q=\pi_Y\).

On \(X\) write \(\langle f,h\rangle_{\pi_X}=f^\top\Pi_X h\), and likewise on \(Y\). By \eqref{core-eq:balance}, \(\langle f,Bg\rangle_{\pi_X}=\langle Af,g\rangle_{\pi_Y}\). Hence \(A,B\) are adjoints and \(K,Q\) reversible,
\begin{gather}
 B=A^*=\Pi_X^{-1}A^\top\Pi_Y,\qquad K=A^*A,\qquad Q=AA^*,\label{core-eq:joint-factorization}\\
 \Pi_XK=A^\top\Pi_YA=K^\top\Pi_X,\qquad \Pi_YQ=B^\top\Pi_XB=Q^\top\Pi_Y.\label{core-eq:reversibility}
\end{gather}
With counting measures, the notation of Diaconis, Khare and Saloff-Coste \cite[Section~1.1, (3)--(5), (7)]{DKSCoupling} becomes
\((\theta,\pi(\theta),f_\theta(x),m(x),k(x,x'))=(y,\pi_Y(y),A(y,x),\pi_X(x),K(x,x'))\).

Write \(\|g\|_{p,\pi_Y}=(\E|g(Y_0)|^p)^{1/p}\) for \(1\le p<\infty\) and \(\|g\|_{\infty,\pi_Y}=\max_y|g(y)|\), and likewise on \(X\). By \eqref{core-eq:joint-factorization} and Jensen with \(\pi_YAf=\pi_X f,\ \pi_XBg=\pi_Yg\),
\begin{equation}\label{eq:gibbs-quadratic}
 \langle f,Kf\rangle_{\pi_X}=\|Af\|_{2,\pi_Y}^2\ge(\pi_X f)^2,\qquad
 \langle g,Qg\rangle_{\pi_Y}=\|Bg\|_{2,\pi_X}^2\ge(\pi_Y g)^2 .
\end{equation}
For \(1\le p<\infty\), applying Jensen's inequality to each row \(B(x,\cdot)\) gives
\[
 \|Bg\|_{p,\pi_X}^p
 =\sum_x\pi_X(x)\Big|\sum_y B(x,y)g(y)\Big|^p
 \le\sum_y\underbrace{\Big(\sum_x\pi_X(x)B(x,y)\Big)}_{\pi_Y(y)}|g(y)|^p
 =\|g\|_{p,\pi_Y}^p.
\]
For \(p=\infty\), each \((Bg)(x)\) is a weighted average of the \(g(y)\), so \(\max_x|(Bg)(x)|\le\max_y|g(y)|\). Taking \(p\)th roots in the finite case and interchanging \(X,Y\) for the corresponding bounds on \(A\), we obtain
\begin{equation}\label{core-eq:conditional-contraction}
 \|Af\|_{p,\pi_Y}\le\|f\|_{p,\pi_X},\qquad
 \|Bg\|_{p,\pi_X}\le\|g\|_{p,\pi_Y}\qquad(1\le p\le\infty).
\end{equation}
For \(Kf=\lambda f\), \(f\ne0\),
\[
 \lambda\|f\|_{2,\pi_X}^2
 =\langle f,Kf\rangle_{\pi_X}
 \overset{\eqref{eq:gibbs-quadratic}}{=}\|Af\|_{2,\pi_Y}^2
 \overset{\eqref{core-eq:conditional-contraction}}{\le}\|f\|_{2,\pi_X}^2.
\]
Dividing by \(\|f\|_{2,\pi_X}^2>0\) gives \(\lambda\in[0,1]\), and likewise for \(Q\).

Let \(\xi\) be a law on \(Y\). To apply \eqref{core-eq:conditional-contraction}, we express the density of \(\xi A\) relative to \(\pi_X\) as a conditional average of \(\xi/\pi_Y\).
\begin{equation}\label{core-eq:centered-density}
 \frac{(\xi A)(x)}{\pi_X(x)}
 =\sum_y\frac{\pi_Y(y)A(y,x)}{\pi_X(x)}\,\frac{\xi(y)}{\pi_Y(y)}
 \overset{\eqref{core-eq:balance}}{=}\big[B(\xi/\pi_Y)\big](x).
\end{equation}
Since \(B\mathbf1=\mathbf1\),
\begin{equation}\label{eq:density-contraction}
 \|(\xi A)/\pi_X-1\|_{p,\pi_X}
 \overset{\eqref{core-eq:centered-density}}{=}\|B(\xi/\pi_Y-1)\|_{p,\pi_X}
 \overset{\eqref{core-eq:conditional-contraction}}{\le}\|\xi/\pi_Y-1\|_{p,\pi_Y}.
\end{equation}
Since \(\pi_X>0\), equality in \eqref{eq:density-contraction} for finite \(p\) holds iff on each row support of \(B\), \(\xi/\pi_Y-1\) is constant for \(p>1\) (strict convexity) or never takes both signs for \(p=1\) (triangle inequality). Equation~\eqref{eq:density-contraction} holds for every stochastic \(A\) with \(\pi_YA=\pi_X\), by taking \(\mu(x,y)=\pi_Y(y)A(y,x)\).

For laws \(\nu,\pi\) with \(\pi>0\), separation is \(\operatorname{sep}(\nu,\pi):=1-\min_x\nu(x)/\pi(x)\), extending \cite[(6.6)]{LP} from transition rows. For a law \(\xi\) on \(Y\) and \(\varepsilon=\operatorname{sep}(\xi,\pi_Y)\),
\begin{equation}\label{eq:sep-contraction}
 \xi\ge(1-\varepsilon)\pi_Y
 \quad\Longrightarrow\quad
 \xi A\ge(1-\varepsilon)\pi_X
 \quad\Longrightarrow\quad
 \operatorname{sep}(\xi A,\pi_X)\le\varepsilon .
\end{equation}

\begin{lemma}\label{lem:pair-spectrum}
For any \(K=BA,\ Q=AB\) with rectangular factors,
\begin{gather}
 KB=BQ,\qquad AK=QA,\label{core-eq:intertwining}\\
 \det(I-zK)=\det(I-zQ).\label{eq:factor-spectrum}
\end{gather}
Thus \(K,Q\) have the same nonzero eigenvalues with algebraic multiplicities. For \(\lambda\ne0\),
\[
 B:\ker(Q-\lambda I)\longrightarrow\ker(K-\lambda I)
 \quad\text{is a bijection with inverse }A/\lambda .
\]
For the Gibbs pair \eqref{core-eq:conditionals}, extending \cite[Remark~3.10]{Dual},
\begin{equation}\label{core-eq:joint-rank}
 \ker K=\ker A,\quad\ker Q=\ker B,\qquad
 \operatorname{rank}K=\operatorname{rank}Q=\operatorname{rank}B=\operatorname{rank}A=\operatorname{rank}\mu .
\end{equation}
\end{lemma}
\begin{proof}
Associativity gives \eqref{core-eq:intertwining} and Sylvester's determinant identity gives \eqref{eq:factor-spectrum}. As in \cite[Theorem~3.8]{Dual}, \(A,B\) map between the eigenspaces by \eqref{core-eq:intertwining}, with \(ABg=\lambda g,\ BAf=\lambda f\).

Apply \(\ker(M^*M)=\ker M\) to \(A,B\) in \eqref{core-eq:joint-factorization}. Rank--nullity and the invertible diagonal factors in \eqref{core-eq:balance} give \eqref{core-eq:joint-rank}.
\end{proof}

Caputo et al.\ \cite[Definition~1 and question after Lemma~9]{CCGP} ask which kernels admit a factorization \(K=BB^*\) at fixed \(\pi_X\). For information structures, Doval and Smolin \cite[Theorem~3, Remark~2 and (A.11)--(A.13)]{DovalSmolin} give criterion (iii) below with \((P,\mu_0,C)=(K,\pi_X^\top,\Pi_XK)\).
\begin{lemma}\label{lem:gibbs-realization}
For a finite kernel \(K\) with \(\pi_XK=\pi_X>0\), the following are equivalent.
\begin{enumerate}
\item[\rm(i)] \(K\) is a Gibbs step \eqref{core-eq:conditionals} with marginal \(\pi_X\) and some finite auxiliary set \(Y\).
\item[\rm(ii)] Two consecutive states at stationarity are conditionally iid given some finite \(Y_0\sim\pi_Y\). With \(A(y,\cdot)\) their common law given \(Y_0=y\), this means
\begin{equation}\label{core-eq:gibbs-pair}
 \pi_X(x)K(x,x')=\sum_{y\in Y}\pi_Y(y)A(y,x)A(y,x')\qquad(x,x'\in X).
\end{equation}
\item[\rm(iii)] \(\Pi_XK\) is \emph{completely positive}, i.e., \(\Pi_XK=\sum_y u_yu_y^\top\) for finitely many vectors \(u_y\ge0\) \cite[definition after (10)]{DovalSmolin}.
\end{enumerate}
\end{lemma}
\begin{proof}
Equation~\eqref{core-eq:reversibility} gives (i) \(\Rightarrow\) (ii). Conversely, summing \eqref{core-eq:gibbs-pair} over \(x'\) gives \(\pi_YA=\pi_X\). For \(\mu(x,y)=\pi_Y(y)A(y,x)\), \eqref{core-eq:reversibility} and \eqref{core-eq:gibbs-pair} give \(\Pi_XBA=A^\top\Pi_YA=\Pi_XK\), hence \(BA=K\). Mixtures of iid pairs are exactly the completely positive laws \cite[Remark~2.3]{BadescuODonnell}, giving (ii) \(\iff\) (iii).
\end{proof}

If \(P\) is reversible with respect to \(\pi_X\), so is \(P^m\). Hence
\begin{equation}\label{eq:even-gibbs}
 \Pi_XP^{2m}=\Pi_XP^mP^m=(P^m)^\top\Pi_XP^m\qquad(m\ge1).
\end{equation}
This is \eqref{core-eq:gibbs-pair} with \(K=P^{2m}\), \(A=P^m\) and \(\pi_Y=\pi_X\). Thus every even power of \(P\) is Gibbs by Lemma~\ref{lem:gibbs-realization}(ii) \(\Rightarrow\) (i).

\subsubsection{Duality and mixing}
An \(X\times Y\) matrix \(J\) is a \emph{duality function} if \(KJ=JQ^\top\) \cite[Section~2, (2)]{RedigSau}. We show that the posterior density relative to the prior \cite[Section~2.1]{DKS} is such a function. By \eqref{core-eq:balance},
\begin{equation}\label{core-eq:density}
 \mathcal D(x,y):=\frac{B(x,y)}{\pi_Y(y)}
 =\frac{\mu(x,y)}{\pi_X(x)\pi_Y(y)}
 =\frac{A(y,x)}{\pi_X(x)}
 =\frac{d\mu}{d(\pi_X\otimes\pi_Y)}(x,y).
\end{equation}
Write \(\E_x,\E_y\) for expectations along \(K,Q\) from \(x,y\), respectively.
\begin{proposition}\label{core-prop:duality}
We have \(K=\mathcal D\mu^\top,\ Q^\top=\mu^\top\mathcal D\). Thus
\[
 K^t\mathcal D=\mathcal D(Q^t)^\top,\qquad
 \text{equivalently}\qquad \E_x\mathcal D(X_t,y)=\E_y\mathcal D(x,Y_t)\quad(t\ge0).
\]
For \(t\ge1\),
\begin{equation}\label{core-eq:transition-density}
 \frac{K^t(x,x')}{\pi_X(x')}
 =\sum_{y,y'}B(x,y)\frac{Q^{t-1}(y,y')}{\pi_Y(y')}B(x',y')
 =\langle\mathcal D(x,\cdot),Q^{t-1}\mathcal D(x',\cdot)\rangle_{\pi_Y}.
\end{equation}
\end{proposition}
\begin{proof}
By \eqref{core-eq:balance} and \eqref{core-eq:density},
\[
 \mathcal D\mu^\top=B\Pi_Y^{-1}\Pi_Y A=K,\qquad
 \mu^\top\mathcal D=B^\top\Pi_X\Pi_X^{-1}A^\top=Q^\top .
\]
Iterate \eqref{core-eq:intertwining} for these factors and take entry \((x,y)\). For \eqref{core-eq:transition-density} take entry \((x,x')\) in
\[
 K^t\Pi_X^{-1}=BQ^{t-1}A\Pi_X^{-1}
 \overset{\eqref{core-eq:density}}{=}BQ^{t-1}\mathcal D^\top
 \overset{\eqref{core-eq:density}}{=}\mathcal D\Pi_Y Q^{t-1}\mathcal D^\top .\qedhere
\]
\end{proof}
Redig and Sau \cite[Theorem~5.1 and Remark~5.1(a)]{RedigSau} describe all duality functions for diagonalizable generators as sums of products of eigenfunctions with matching eigenvalues. Giardin\`a et al.\ \cite[Theorem~2.10(1a)]{GKRV} construct duality functions from symmetries. Here Proposition~\ref{core-prop:duality} gives \(SK=KS\implies K(S\mathcal D)=SK\mathcal D=(S\mathcal D)Q^\top\). Does every duality function have the form \(S\mathcal D\) with \(SK=KS\)?
\begin{proposition}\label{prop:classified-dualities}
\(KJ=JQ^\top\) iff \(J\) has the unique decomposition
\[
 J=S\mathcal D+J_0,\qquad SK=KS,\qquad S|_{\ker K}=0,\qquad KJ_0=J_0Q^\top=0.
\]
Consequently \(K^tJ=SK^t\mathcal D\) for \(t\ge1\).
\end{proposition}
\begin{proof}
By reversibility \(K,Q^\top\) are diagonalizable, with eigenspaces \(E_\lambda,F_\lambda\). Suppose \(KJ=JQ^\top\). Then \(JF_\lambda\subseteq E_\lambda\). For \(\lambda\ne0\), Lemma~\ref{lem:pair-spectrum} with \(\mathcal D,\mu^\top\) from Proposition~\ref{core-prop:duality} gives \(\mathcal D:F_\lambda\xrightarrow{\sim}E_\lambda\). For \(J_0=J-S\mathcal D\),
\[
 J_0Q^\top=0\iff J_0|_{F_\lambda}=0\ (\lambda\ne0)
 \iff S(\mathcal Dg)=Jg\quad(g\in F_\lambda,\ \lambda\ne0).
\]
By Lemma~\ref{lem:pair-spectrum}, each \(f\in E_\lambda\) with \(\lambda\ne0\) has a unique preimage \(g=\mu^\top f/\lambda\) in \(F_\lambda\), so \(Sf=Jg\in E_\lambda\). Together with \(S|_{E_0}=0\) this defines \(S\) uniquely. Since \(S\) preserves each \(E_\lambda\), \(SK=KS\), so \(KJ_0=KJ-SK\mathcal D=J_0Q^\top=0\). Conversely, Proposition~\ref{core-prop:duality} gives
\[
 K^tJ=SK^t\mathcal D=S\mathcal D(Q^t)^\top=J(Q^t)^\top\qquad(t\ge1).\qedhere
\]
\end{proof}

How does the order of draws affect mixing? For a finite kernel \(P\) with stationary law \(\pi>0\) and initial law \(\nu\), put
\begin{equation}\label{eq:distance-time}
 D^\nu_{P,p}(t)=\|\nu P^t/\pi-1\|_{p,\pi},\qquad
 T^\nu_{P,p}(\varepsilon)=\min\{t\ge0:D^\nu_{P,p}(t)\le\varepsilon\}
\end{equation}
for \(t\in\mathbb Z_{\ge0},\ 1\le p\le\infty,\ \varepsilon>0\), with \(\min\varnothing=\infty\). The superscript \(x\) denotes the initial law \(\delta_x\), and \(\max\) denotes the maximum over starting states. For TV and separation \cite[(4.2), (4.22), (6.7)]{LP} write
\[
 d_P^\nu(t)=\tfrac12 D^\nu_{P,1}(t),\quad d_P(t)=\max_x d_P^x(t),\qquad
 \operatorname{sep}_\nu(P,t)=\operatorname{sep}(\nu P^t,\pi),\quad s_P(t)=\max_x\operatorname{sep}_x(P,t).
\]

\begin{proposition}[One-step comparison]\label{prop:one-step-transfer}
Let \(K=BA,\ Q=AB\) for any stochastic \(A,B\). Choose a stationary law \(\pi_X\) for \(K\), put \(\pi_Y=\pi_XB\), and restrict to the marginal supports. For every law \(\xi\) on \(Y\),
\begin{equation}\label{eq:initial-law-transfer}
 D^\xi_{Q,p}(t+1)\le D^{\xi A}_{K,p}(t)\le D^\xi_{Q,p}(t),\qquad
 T^{\xi A}_{K,p}(\varepsilon)\le T^\xi_{Q,p}(\varepsilon)\le T^{\xi A}_{K,p}(\varepsilon)+1.
\end{equation}
In particular \(D^{\max}_{Q,p}(t+1)\le D^{\max}_{K,p}(t)\) and likewise with \(K,Q\) exchanged. If either worst-case time is finite, both are finite and differ by at most one. The bounds also hold for separation.
\end{proposition}
\begin{proof}
Since \(\pi_YA=\pi_XBA=\pi_X\) and \(Q^tA=AK^t\) by \eqref{core-eq:intertwining},
\[
\begin{array}{ccccc}
 \xi Q^t&\xrightarrow{A}&(\xi A)K^t&\xrightarrow{B}&\xi Q^{t+1}\\
 \pi_Y&\xrightarrow{A}&\pi_X&\xrightarrow{B}&\pi_Y .
\end{array}
\]
Each arrow contracts \(L^p\) distance and separation by \eqref{eq:density-contraction}--\eqref{eq:sep-contraction}. For the mixing times in \eqref{eq:initial-law-transfer}, take \(t=T^\xi_{Q,p}(\varepsilon)\) in the right-hand distance inequality and \(t=T^{\xi A}_{K,p}(\varepsilon)\) in the left, whenever finite. By convexity in the initial law,
\[
 D^y_{Q,p}(t+1)
 \overset{\eqref{eq:initial-law-transfer}}{\le}D^{\delta_y A}_{K,p}(t)
 \le\sum_x A(y,x)D^x_{K,p}(t)
 \le\max_{x:A(y,x)>0}D^x_{K,p}(t).
\]
Separation is also convex as a maximum of affine functions. Maximize over \(y\) and exchange \(K,Q\).
\end{proof}

For ordinary Burnside chains, \(A(g,x)>0\iff gx=x\). At time \(t-1\), halve the last bound for \(p=1\) or square it for \(p=2\) to recover \cite[Theorem~3.14 and Corollary~3.20]{Dual}, respectively.

\begin{remark}[Cutoff transfer]\label{rem:cutoff-transfer}
For TV, separation or fixed \(L^p\), let \(D_n(t)\) and \(\widetilde D_n(t)\) denote the distances to stationarity at time \(t\) for \(Q_n\) and \(K_n\), respectively. Start \(Q_n\) from \(\xi_n\) and \(K_n\) from \(\xi_n A_n\) as in \eqref{eq:initial-law-transfer}, or take the worst case for each chain. Proposition~\ref{prop:one-step-transfer} and monotonicity give, in either order,
\[
D_n(t+1)\le\widetilde D_n(t)\le D_n(t-1)
\qquad(t\ge1).
\]
Assume both distances vanish at infinity and
\(\limsup_n D_n(0)=\limsup_n\widetilde D_n(0)>0\).
Since a one-step shift is \(o(t_n)\) for \(t_n\to\infty\) and \(O(w_n)\) for \(w_n\ge1\), cutoff at \(t_n\) and windows \(1\le w_n=o(t_n)\) transfer both ways \cite[Definition~2.1(c2)--(c3)]{CSC}, extending \cite[Corollary~3.17]{Dual}.

Suppose \(w_n\to\infty\) and \(D_n(s_n(u))\to F(u)\) for every \(u\in\mathbb R\), where \(s_n(u)=\lfloor t_n+uw_n\rfloor\). For fixed \(\delta>0\), eventually \(\delta w_n\ge1\), so monotonicity gives
\[
\underbrace{D_n(s_n(u+\delta))}_{\longrightarrow F(u+\delta)}
\le\widetilde D_n(s_n(u))
\le\underbrace{D_n(s_n(u-\delta))}_{\longrightarrow F(u-\delta)}.
\]
Letting \(n\to\infty\), then \(\delta\downarrow0\), gives
\(\widetilde D_n(s_n(u))\to F(u)\) at every continuity point of \(F\).
\end{remark}

Write \(\chi_x^2(P,t)=(D^x_{P,2}(t))^2\) for chi-square distance and \(\chi_{\rm av}^2(P,t)=\sum_x\pi(x)\chi_x^2(P,t)\) for its stationary average. Use the time reversal \(P^*(y,x)=\pi(x)P(x,y)/\pi(y)\) and Hilbert--Schmidt norm \(\|M\|_{\rm HS}^2=\operatorname{tr}(M^*M)\) in the stationary inner products. The pointwise formula for \(Q\) extends \cite[Theorem~3.19, first display]{Dual}.
\begin{lemma}\label{lem:return-bounds}
For \(P\) as in \eqref{eq:distance-time} and \(t\ge0\),
\begin{equation}\label{eq:return-identities}
 1+\chi_x^2(P,t)=\frac{[P^t(P^*)^t](x,x)}{\pi(x)},\qquad
 1+\chi_{\rm av}^2(P,t)=\|P^t\|_{\rm HS}^2 .
\end{equation}
For reversible \(P\), \(P^*=P\), so \eqref{eq:return-identities} gives \(1+\chi_x^2(P,t)=P^{2t}(x,x)/\pi(x)\) \cite[Section~2.2, (3)]{Dual}.
For Gibbs pairs and \(t\ge1\),
\[
 1+\chi_y^2(Q,t)=\sum_{x,x'}A(y,x)A(y,x')\frac{K^{2t-1}(x,x')}{\pi_X(x')},
 \qquad \chi_{\rm av}^2(K,t)=\chi_{\rm av}^2(Q,t).
\]
\end{lemma}
\begin{proof}
Expanding the square and using \((P^t)^*=(P^*)^t\) gives
\[
 1+\chi_x^2(P,t)=\sum_z\frac{P^t(x,z)^2}{\pi(z)}
 =\frac{1}{\pi(x)}\sum_z P^t(x,z)(P^*)^t(z,x).
\]
Averaging gives \(\operatorname{tr}(P^t(P^*)^t)=\|P^t\|_{\rm HS}^2\). For Gibbs pairs, exchange \(X,Y\) in \eqref{core-eq:transition-density} at time \(2t\) and entry \((y,y)\). By reversibility and cyclicity of the trace,
\[
 1+\chi_{\rm av}^2(K,t)
 \overset{\eqref{eq:return-identities}}{=}\operatorname{tr}[(BA)^{2t}]
 =\operatorname{tr}[(AB)^{2t}]
 \overset{\eqref{eq:return-identities}}{=}1+\chi_{\rm av}^2(Q,t).\qedhere
\]
\end{proof}
\subsubsection{Lumpability and exact reduction}
Let \(K\) be any finite kernel with stationary law \(\pi_X>0\). For a partition \(X=\bigsqcup_{i\in I}E_i\), let \(\rho_X(x)=i\) on \(E_i\). Put
\begin{equation}\label{eq:block-lift}
 R_X(x,i)=\ind_{\{x\in E_i\}},\qquad
 \bar\pi_X=\pi_XR_X,\qquad U_X(i,x)=\frac{\pi_X(x)R_X(x,i)}{\bar\pi_X(i)}\overset{\eqref{core-eq:joint-factorization}}{=}R_X^*(i,x).
\end{equation}
\(R_X\) sends \(x\) to its block. Its adjoint \(U_X\) draws from \(\pi_X(\cdot\mid E_i)\), so \(\bar\pi_X U_X=\pi_X\). Each draw projects back to \(i\), giving \(U_XR_X=I\). The reverse product \(P_X:=R_XU_X\) averages functions within each block under \(\pi_X\), hence projects orthogonally onto block-constant functions. Likewise on \(Y\).

The block chain \(\bar K\) averages over the starting block. We call the reduction \emph{exact} if lifting the final block recovers the law from each starting point,
\[
 \begin{aligned}
 \bar K&:=U_XKR_X, & i&\xrightarrow{U_X}x\xrightarrow{K}x'\xrightarrow{R_X}j,\\
 K&=R_X\bar K U_X, & x&\xrightarrow{R_X}i\xrightarrow{\bar K}j\xrightarrow{U_X}x'.
 \end{aligned}
\]
In column notation, \(K^\top=U_X^\top\bar K^\top R_X^\top\) is Bittracher and Sch\"utte's aggregation formula \cite[Definition~2.1 and Proposition~2.6, (7)]{BittracherSchutte}. For irreducible \(K\) and \(|I|\ge2\), \(\bar K\mapsto R_X\bar K U_X\) is the memoryless embedding \cite[Definition~4.3 and Section~4.4.2]{WolferWatanabe} with \(\kappa=\rho_X,\ L(z)=U_X(j,z)\) on \(E_j\).

By \eqref{eq:block-lift},
\begin{equation}\label{eq:block-flow}
 \bar\pi_X\bar K=\pi_XKR_X=\bar\pi_X,\qquad
 \diag(\bar\pi_X)\bar K=R_X^\top\Pi_X K R_X .
\end{equation}
Thus symmetry of \(\Pi_XK\) implies reversibility of \(\bar K\). For \(K=BA\) in \eqref{core-eq:conditionals}, sum \eqref{core-eq:balance} over \(E_i\) to get
\begin{equation}\label{eq:block-posterior}
 \bar\pi_X(i)(U_XB)(i,y)\overset{\eqref{eq:block-lift}}{=}(R_X^\top\mu)(i,y)=\pi_Y(y)(AR_X)(y,i).
\end{equation}
Thus \((\rho_X(X_0),Y_0)\) gives \(\bar K=(U_XB)(AR_X)\) with dual \((AR_X)(U_XB)=AP_XB\).

Under \emph{strong lumpability}, the law of the next block depends on \(x\) only through \(\rho_X(x)\) \cite[Definition~2.18]{CGRW}. Since \(\bar K^*=U_XK^*R_X\), the tests for \(K,K^*\) use row sums and weighted column sums,
\[
\begin{aligned}
 KR_X=R_X\bar K &\iff \sum_{z\in E_j} K(x,z)=\bar K(i,j),\\
 K^*R_X=R_X\bar K^* &\iff \sum_{z\in E_j}\frac{\pi_X(z)}{\pi_X(x)}K(z,x)=\bar K^*(i,j)
\end{aligned}
\qquad (i,j\in I,\ x\in E_i).
\]
Uniform \(\pi_X\) gives ordinary column sums. Under detailed balance the tests coincide.

Let \(\Delta(\nu,\pi)\) vanish exactly when \(\nu=\pi\) and satisfy data processing, \(\Delta(\nu M,\pi M)\le\Delta(\nu,\pi)\) for stochastic \(M\) with \(\pi,\pi M>0\). Examples include \(L^p\) distances, TV and separation by \eqref{eq:density-contraction}--\eqref{eq:sep-contraction}.

\begin{lemma}\label{lem:lifted-starts}
Let \(\alpha\) be a probability law on \(I\).
\begin{enumerate}
\item[\rm(i)] For \(x\in E_i\),
\begin{equation}\label{eq:lift-density}
\frac{(\alpha U_X)(x)}{\pi_X(x)}
=\frac{\alpha(i)}{\bar\pi_X(i)},\qquad
\Delta(\alpha U_X,\pi_X)=\Delta(\alpha,\bar\pi_X).
\end{equation}
\item[\rm(ii)] If \(K^*\) lumps strongly to \(\bar K^*\), then \(K\) lumps weakly to \(\bar K\) from \(\alpha U_X\) \cite[Definition~2.2]{CGRW}, with
\[
\Delta(\alpha U_XK^t,\pi_X)
=\Delta(\alpha\bar K^t,\bar\pi_X)
\qquad(t\ge0).
\]
In particular, for reversible strongly lumpable chains, this holds from every state forming a singleton block.
\end{enumerate}
\end{lemma}
\begin{proof}
(i) For \(x\in E_i\), only \(i\) contributes to the sum, so
\[
(\alpha U_X)(x)
=\alpha(i)U_X(i,x)
\overset{\eqref{eq:block-lift}}{=}
\frac{\alpha(i)\pi_X(x)}{\bar\pi_X(i)}.
\]
By data processing under \(U_X\) and then \(R_X\), using \(\bar\pi_XU_X=\pi_X\) and \(U_XR_X=I\),
\[
\Delta(\alpha,\bar\pi_X)
\ge\Delta(\alpha U_X,\pi_X)
\ge\Delta(\alpha U_XR_X,\pi_XR_X)
=\Delta(\alpha,\bar\pi_X).
\]

(ii) Taking adjoints with \(R_X^*=U_X\) and iterating gives
\begin{equation}\label{eq:invariant-start-density}
K^*R_X=R_X\bar K^*
\iff U_XK=\bar K U_X
\implies U_XK^t=\bar K^tU_X
\qquad(t\ge0).
\end{equation}
Since \(U_X(i,E_i)=1\), the intertwining \(U_XK=\bar K U_X\) gives \emph{exact lumping} in the sense of \cite[converse to (2.4), pp.~26--27]{CGRW} from the mixture \(\alpha U_X\). In particular, \((\rho_X(X_t))_{t\ge0}\) is Markov with kernel \(\bar K\).

By \eqref{eq:invariant-start-density}, \(X_t\sim(\alpha\bar K^t)U_X\). Thus, given the current block \(j\), \(X_t\) has law \(U_X(j,\cdot)\). By \cite[Proposition~2.26]{CGRW}, conditioning additionally on the preceding blocks leaves this law unchanged.

Finally,
\[
\Delta(\alpha U_XK^t,\pi_X)
\overset{\eqref{eq:invariant-start-density}}{=}
\Delta(\alpha\bar K^tU_X,\pi_X)
\overset{\eqref{eq:lift-density}}{=}
\Delta(\alpha\bar K^t,\bar\pi_X).
\]
For reversible \(K\), \(K^*=K\) and \(\bar K^*=\bar K\) by \eqref{eq:block-flow}. If \(E_i=\{x\}\), take \(\alpha=\delta_i\), so \(\alpha U_X=\delta_x\).
\end{proof}
The proof of Lemma~\ref{lem:lifted-starts}(ii) gives exact lumping in the sense of \cite{CGRW} from every lift, including \(\pi_X=\bar\pi_XU_X\). Conversely, exact lumping from \(\pi_X\) implies strong lumpability of \(K^*\) \cite[Corollary~10.2, \(P=K^*,\ \alpha=\pi_X,\ f=\rho_X\)]{CGRW}. Thus, by \eqref{eq:invariant-start-density} and \(U_XR_X=I\), their condition at stationarity is equivalent to \(\nu K=\nu R_X\bar K U_X\) for every lift \(\nu=\alpha U_X\). Exact reduction requires the same identity for \emph{every} initial law \(\nu\).

A statistic is \emph{sufficient} for a family of laws if their conditional laws on each block agree whenever defined \cite[(1.1)]{DiaconisSuff}. The coarsest such statistic is \emph{minimal sufficient}. For example, in the colored top-\(m\)-to-random shuffle started from the identity, the largest \(r\) for which the \(r\) largest labels appear in increasing order with color zero is sufficient for the time parameter \cite[Theorem~2.1 and p.~137 after (2.3), \(p=1\)]{DFP}, \cite[Corollary~4.5, (36)]{FengShuffle}. Here we consider sufficiency for the rows of a kernel \(M\). Any common conditional law on \(E_i\) must equal that of their mixture \(\eta M=\pi_X\), namely \(U_X(i,\cdot)\), where \(\eta>0\) is the prior. Thus sufficiency means \(M=MP_X\), equivalently \(P_XM^*=M^*\) by taking adjoints. The coarsest such partition groups equal posteriors \(M^*(x,\cdot)\) \cite[Section~II, after (1)]{James}.

\begin{theorem}[Exact reduction]\label{prop:core-exact-reduction}
Fix a partition of \(X\), a divergence \(\Delta\) as above and an integer \(t\ge1\). For the Gibbs pair \eqref{core-eq:conditionals}, the following are equivalent.
\begin{enumerate}
\item[\rm(i)] Within blocks the rows of \(B\) agree (\(P_XB=B\)), equivalently those of \(\mu\) are proportional.
\item[\rm(ii)] The dual is unchanged, \((AR_X)(U_XB)=Q\).
\item[\rm(iii)] The reduction is exact, \(K=R_X\bar K U_X\).
\item[\rm(iv)] For every initial law \(\nu\), \(\Delta(\nu K^t,\pi_X)=\Delta(\nu R_X\bar K^t,\bar\pi_X)\).
\item[\rm(v)] For every \(\nu\), \(\rho_X\) is sufficient for \((\nu K,\pi_X)\), i.e., \((\nu K)/\pi_X\) is block-constant.
\item[\rm(vi)] \(K=CD,\ \bar K=DC\) for stochastic \(C:X\to I,\ D:I\to X\).
\item[\rm(vii)] \(K,\bar K\) have the same nonzero eigenvalues with algebraic multiplicities.
\item[\rm(viii)] \(\operatorname{tr}K=\operatorname{tr}\bar K\).
\item[\rm(ix)] \(\chi^2_{\rm av}(K,t)=\chi^2_{\rm av}(\bar K,t)\).
\item[\rm(x)] Every diagonal block \(K[E_i,E_i]\) has rank one.
\end{enumerate}
No irreducibility is required. In (iv) it suffices to test laws with \(\nu R_X=\bar\pi_X\). Grouping equal rows of \(B\) gives the coarsest exact partition, minimal sufficient for the rows of \(A\) and of every positive power of \(K\). For this partition, \(\bar K\) has full rank iff the distinct rows of \(B\) are linearly independent.

Suppose only that \(\pi_XK=\pi_X>0\). Then (iii) implies (iv)--(ix). Subscript \(1\) means \(t=1\).
\[
\begin{array}{ll}
\textnormal{Arbitrary }K
&\textup{(iii)}\iff\textup{(ix)}_1
\iff[\textup{(iv)}_1\textup{ and (v)}],\\[3pt]
\textnormal{Normal }K\ (KK^*=K^*K)
&\textup{(iii)--(vii), (ix) and }P_XK^t=K^t
\textup{ are equivalent},\\[3pt]
\textnormal{Self-adjoint positive semidefinite }K
&\textup{(iii)--(x) are equivalent}.
\end{array}
\]
\end{theorem}
\begin{proof}
We prove the equivalences with (iii) in the order of the table, concluding with (i) and (ii) for Gibbs pairs. For any \(K\) with \(\pi_XK=\pi_X>0\), we first prove
\[
\textup{(iii)}\implies\textup{(iv)--(ix)},\qquad
[\textup{(iv)}_1\textup{ and (v)}]
\iff\textup{(iii)}\iff\textup{(ix)}_1.
\]

Assume (iii). Since \(U_XR_X=I\),
\begin{equation}\label{eq:core-retract}
KR_X=R_X\bar K,\qquad
U_XK=\bar K U_X,\qquad
K^t=R_X\bar K^tU_X\quad(t\ge1).
\end{equation}
Since \(\nu K^t=(\nu R_X\bar K^t)U_X\), Lemma~\ref{lem:lifted-starts}(i) gives (iv) for every admissible \(\Delta\) and
\begin{equation}\label{eq:core-density-reconstruction}
\frac{(\nu K^t)(x')}{\pi_X(x')}
\overset{\eqref{eq:lift-density}}{=}
\frac{(\nu R_X\bar K^t)(i)}{\bar\pi_X(i)}
\qquad(x'\in E_i,\ t\ge1).
\end{equation}
Take \(t=1\) in \eqref{eq:core-density-reconstruction} for (v). For (ix), take \(\nu=\delta_x\) and the \(L^2\) distance in (iv), square and average over \(x\sim\pi_X\), using \(\rho_X(x)\sim\bar\pi_X\). Taking \(C=R_X,\ D=\bar K U_X\) gives (vi), hence (vii) by \eqref{eq:factor-spectrum} and (viii) by summing eigenvalues.

Exactness is sufficiency for the rows of both \(K,K^*\), equivalently aggregability of both \cite[Definition~3]{ZhangWang}. Indeed, \(P_X^2=P_X=P_X^*\) gives
\begin{equation}\label{eq:exact-sides}
 \textup{(iii)} \iff K=P_XKP_X \iff P_XK=K=KP_X \iff [P_XK=K\ \text{and}\ P_XK^*=K^*].
\end{equation}

We derive the two identities \(P_XK=K\) and \(KP_X=K\) from (iv)\(_1\) and (v), respectively. In (iv), move the stationary mass at \(x'\) to \(x\) in the same block. Put \(\nu=\pi_X+\pi_X(x')(\delta_x-\delta_{x'})\). Then \(\nu R_X=\bar\pi_X\), so by \eqref{eq:block-flow} and (iv),
\[
\nu R_X\bar K^t=\bar\pi_X
\implies \Delta(\nu K^t,\pi_X)=0
\implies \nu K^t=\pi_X.
\]
Subtracting \(\pi_XK^t=\pi_X\) gives \(0=\pi_X(x')\bigl[K^t(x,\cdot)-K^t(x',\cdot)\bigr]\). Thus \(K^t\) has identical rows within blocks. By \eqref{eq:block-lift}, a law has block-constant density iff it is unchanged by \(P_X\). Hence
\begin{equation}\label{eq:reversible-reconstruction}
\textup{(iv)}\implies P_XK^t=K^t,\qquad
\textup{(v)}\iff \nu K=\nu KP_X\ \text{for all }\nu
\iff K=KP_X.
\end{equation}
At \(t=1\), (iv) and (v) therefore give (iii) by \eqref{eq:exact-sides}.

For \(\textup{(ix)}_1\iff\textup{(iii)}\), take independent \(x,z\sim\pi_X\) with blocks \(i,j\). Conditioning and Pythagoras give, by Choi and Wang \cite[(2.6), (3.6) and Proposition~3.3]{ChoiWang} with \((P,G,Q)=(K,P_X,\mathbf1\pi_X)\), \(t=1\) and the quadratic generator,
\begin{equation}\label{eq:one-step-loss}
\begin{aligned}
\mathbb E\left[
\frac{K(x,z)}{\pi_X(z)}
\,\middle|\,i,j\right]
&\overset{\eqref{eq:block-flow}}{=}
\frac{\bar K(i,j)}{\bar\pi_X(j)}
\overset{\eqref{eq:block-lift}}{=}
\frac{(P_XKP_X)(x,z)}{\pi_X(z)},\\
\chi^2_{\rm av}(K,1)-\chi^2_{\rm av}(\bar K,1)
&\overset{\eqref{eq:return-identities}}{=}
\|K\|_{\rm HS}^2-\|\bar K\|_{\rm HS}^2
=\|K-P_XKP_X\|_{\rm HS}^2.
\end{aligned}
\end{equation}
Thus (ix)\(_1\) holds iff \(K=P_XKP_X\), which is (iii) by \eqref{eq:exact-sides}.

Suppose now that \(K\) is \emph{normal}. We prove that each of (iv)--(vii) and (ix) implies (iii). The spectral theorem gives \(\operatorname{ran}K^t=\operatorname{ran}K=\operatorname{ran}K^*\) for \(t\ge1\). Hence by \eqref{eq:exact-sides},
\[
\textup{(iii)}\iff P_XK^t=K^t\iff P_XK^*=K^*.
\]
Each of (iv) and (v) suffices by \eqref{eq:reversible-reconstruction}, taking adjoints in \(K=KP_X\) for (v).

Since (vi) implies (vii), it remains to deduce \(P_XK^t=K^t\) from either (vii) or (ix). Apply \eqref{eq:one-step-loss} to \(M=(P_XK)^t\), for which \(\pi_XM=\pi_X\) and \(U_XMR_X=(U_XKR_X)^t=\bar K^t\). Schur triangularization gives the first inequality and normality of \(K\) the last equality,
\[
 \sum_j|\lambda_j(\bar K)|^{2t} \le\|\bar K^t\|_{\rm HS}^2 \overset{\eqref{eq:one-step-loss}}{\le}\|(P_XK)^t\|_{\rm HS}^2 \le\|P_XK^t\|_{\rm HS}^2 \le\|K^t\|_{\rm HS}^2 =\sum_j|\lambda_j(K)|^{2t}.
\]
For normal \(A,B\), Liu \cite[Proposition~3.3, (3.4) and (2.3)]{Liu} gives \(\|(AB)^t\|\le\|A^tB^t\|\) for every unitarily invariant norm. Take \(A=P_X=P_X^t,\ B=K\) and the Hilbert--Schmidt norm for the third inequality. The fourth follows by orthogonal projection. In (vii) the sums agree. In (ix) the outer norms agree by \eqref{eq:return-identities}. In either case,
\[
\|(I-P_X)K^t\|_{\rm HS}^2
=\|K^t\|_{\rm HS}^2-\|P_XK^t\|_{\rm HS}^2=0
\implies P_XK^t=K^t\iff\textup{(iii)}.
\]

For \emph{self-adjoint positive semidefinite} \(K\), it remains to prove \(\textup{(viii)}\iff\textup{(iii)}\iff\textup{(x)}\). Take \(B\) from \eqref{core-eq:conditionals} for Gibbs pairs and \(B=K^{1/2}\) otherwise. Then \(K=BB^*\) and \(B\mathbf1=\mathbf1\). For \(L=(I-P_X)B\), orthogonality and cyclicity give
\[
L^*L=B^*B-B^*P_XB,\qquad
\operatorname{tr}K-\operatorname{tr}\bar K
=\operatorname{tr}(L^*L)=\|L\|_{\rm HS}^2.
\]
Thus \(\textup{(iii)}\implies\textup{(viii)} \iff L=0\iff P_XB=B \implies K=P_XKP_X\). On a block \(E\), write \(B_E=B[E,\cdot]\) with weights \(\pi_X|_E\). Then
\[
\operatorname{rank}K[E,E]
=\operatorname{rank}(B_EB_E^*)
=\operatorname{rank}B_E.
\]
Since \(B_E\mathbf1=\mathbf1\), its rows are proportional iff they are identical. Hence \(\textup{(x)}\iff L=0\iff\textup{(iii)}\).

For \emph{Gibbs pairs}, only (i) and (ii) remain. Since \(A=B^*\), \(Q-(AR_X)(U_XB) =B^*(I-P_X)B=L^*L\). Combining the preceding equivalences gives, for every \(t\ge1\),
\[
\textup{(ii)}\iff L=0\iff\textup{(i)}
\iff\textup{(iii)}\iff P_XK^t=K^t.
\]
Thus grouping equal rows of \(B\) gives the coarsest exact partition. By \eqref{core-eq:joint-factorization}, \(A,K^t\) under \(\pi_Y,\pi_X\) have posteriors \(B,K^t\), respectively. Hence the same partition is minimal sufficient for both. For this partition, \(U_XB\) lists the distinct rows of \(B\). Applying \eqref{core-eq:joint-rank} to the Gibbs pair in \eqref{eq:block-posterior} gives \(\operatorname{rank}\bar K=\operatorname{rank}(U_XB)\), which proves the full-rank criterion.
\end{proof}

For reversible \(K\), the lift \(P_XKP_X=R_X\bar K U_X\) attains the minimum squared error \eqref{eq:one-step-loss} for the given partition \cite[(7), (9)--(12), (14), \(p=K,\ \widehat p^*=\bar K,\ t=1\)]{ELV}. Since this lift reduces exactly to \(\bar K\), it may replace \(\bar K\) in (vii)--(ix). Thus for ergodic reversible \(K\) with \(|I|\ge2\), (iii) \(\iff\) (ix) follows from Choi and Wang \cite[Corollary~4.3, \(P=K,\ G=P_X\)]{ChoiWang}.

For Gibbs pairs, reversing the factors in \(BA\) and \((P_XB)(AP_X)\) gives \(Q\) and \(AP_XB\), preserving (vii) and (viii) by \eqref{eq:factor-spectrum}. On mean-zero functions each spectrum loses one copy of \(1\). For \(|I|\ge2\), \(P_X\) fixes nonzero centered block indicators, so \(\|P_X\|=1\). If both chains are Harris ergodic, Khare and Hobert \cite[Theorem~1(3) and Remark~1, \((K,K^*,R)=(Q,AP_XB,P_X)\)]{KhareHobert} give (vii) \(\iff\) (viii).

To test Theorem~\ref{prop:core-exact-reduction}(iv)\(_1\) for \(\pi_XK=\pi_X>0\), center each column density, \(h_z:=K(\cdot,z)/\pi_X(z)-1\).

\begin{proposition}\label{prop:one-step-tests}
The coarsest exact partition groups states with equal rows in both \(K\) and \(K^*\). For exactness, (v) suffices if \(K\) lumps strongly, and (iv)\(_1\) suffices if \(K^*\) lumps strongly.

For \(1<p<\infty\),
\[
 \textup{(iii)}\iff\textup{(iv)}_1\ \text{for }L^p\iff
 \sum_x\pi_X(x)\big(D^x_{K,p}(1)\big)^p=\sum_i\bar\pi_X(i)\big(D^i_{\bar K,p}(1)\big)^p .
\]
For total variation,
\[
 \textup{(iv)}_1\iff P_XK=K\quad\text{and}\quad
 \frac{h_y}{\|h_y\|_{2,\pi_X}}=\frac{h_z}{\|h_z\|_{2,\pi_X}}
 \quad(y,z\in E_i,\ h_y,h_z\ne0).
\]
Thus if \(\|h_z\|_{2,\pi_X}\) is constant within blocks, the TV test characterizes exactness.
\end{proposition}
\begin{proof}
Use \eqref{eq:exact-sides} for the row test. For the second implication, \eqref{eq:invariant-start-density} gives \(U_XK=\bar K U_X\).
\[
 \begin{aligned}
 KR_X=R_X\bar K,\ \textup{(v)} &\ \Longrightarrow\ R_X\bar K U_X=KP_X\overset{\eqref{eq:reversible-reconstruction}}{=}K,\\
 K^*R_X=R_X\bar K^*,\ \textup{(iv)}_1 &\ \Longrightarrow\ R_X\bar K U_X=P_XK\overset{\eqref{eq:reversible-reconstruction}}{=}K .
 \end{aligned}
\]
For \(1<p<\infty\), the averages are the \(p\)th powers in \eqref{eq:density-contraction} for \(\Pi_XK,\ \pi_X\otimes\pi_X\) projected onto block pairs. Theorem~\ref{prop:core-exact-reduction} and strict convexity give
\[
 \textup{(iii)}\Rightarrow\textup{(iv)}_1\Rightarrow\text{equal averages}\iff
 \frac{K(x,z)}{\pi_X(z)}=\frac{\bar K(i,j)}{\bar\pi_X(j)}\quad(x\in E_i,\ z\in E_j)
 \overset{\eqref{eq:one-step-loss}}{\iff} K=P_XKP_X .
\]

For TV, (iv)\(_1\) forces \(P_XK=K\) by \eqref{eq:reversible-reconstruction}. Under this condition \(\nu R_X\bar K=\nu KR_X\). Apply the sign test after \eqref{eq:density-contraction} to \(R_X\) \cite[Proposition~2.6(a)]{Dual},
\[
 (\nu K)(z)-\pi_X(z)=\pi_X(z)\nu h_z,\qquad
 \textup{(iv)}_1\iff(\nu h_y)(\nu h_z)\ge0\quad(\forall\nu,i,\ y,z\in E_i).
\]
Positive multiples suffice. Conversely, normalize \(h_y,h_z\ne0\) to unit vectors \(u,v\). Since \(\pi_Xu=\pi_Xv=0\), for small \(\varepsilon>0\),
\[
 \nu/\pi_X=1+\varepsilon(u-v)\quad\Longrightarrow\quad
 \nu u=-\nu v=\varepsilon(1-\langle u,v\rangle_{\pi_X})
 =\tfrac{\varepsilon}2\|u-v\|_{2,\pi_X}^2 .
\]
The sign test forces \(u=v\). Equal norms give \(h_y=h_z\), so \(KP_X=K=P_XK\), i.e., (iii) by \eqref{eq:exact-sides}.
\end{proof}

For uniform \(\pi_X\) and blocks \(\{1,2\},\{3\}\), take \(K=\mathbf1\pi_X+\tfrac1{18}(1,1,-2)^\top(1,2,-3)\). Then \(P_XK=K\) and \(h_2=2h_1\ne0\). Thus the TV test holds, yet \(KP_X\ne K\) since columns 1 and 2 differ.

We now partition both sides of the Gibbs pair \eqref{core-eq:conditionals}. Compressing \(Q\) gives \(\bar Q=U_YQR_Y\). The two blocks have joint law \(\bar\mu=R_X^\top\mu R_Y\). Summing \eqref{eq:block-posterior} over \(Y\)-blocks gives their conditional kernels,
\[
 \bar B(i,j):=\frac{\bar\mu(i,j)}{\bar\pi_X(i)}=(U_XBR_Y)(i,j),\qquad
 \bar A(j,i):=\frac{\bar\mu(i,j)}{\bar\pi_Y(j)}=(U_YAR_X)(j,i).
\]

\begin{remark}\label{rem:paired-lumping}
Strong lumping of both factors passes to the products \cite[Definition~3.34 and Theorem~3.35]{Dual}. For Gibbs pairs each product tests one factor,
\begin{equation}\label{eq:paired-lumping}
 AR_X=R_Y\bar A\iff\bar K=\bar B\bar A,\qquad
 BR_Y=R_X\bar B\iff\bar Q=\bar A\bar B .
\end{equation}
By \eqref{eq:block-posterior}, the dual kernel for \((Y_0,\rho_X(X_0))\) is \(\bar K=(U_XB)(AR_X)\). Grouping the states of \(Y\) into blocks gives the dual kernel \((U_XBR_Y)(U_YAR_X)=\bar B\bar A\). By Theorem~\ref{prop:core-exact-reduction}(i)--(ii), these kernels agree precisely when \(AR_X\) has identical rows within each \(Y\)-block. The second equivalence follows by interchanging \(X\) and \(Y\). When both factors lump, \(\operatorname{tr}K-\operatorname{tr}\bar K=\operatorname{tr}Q-\operatorname{tr}\bar Q\) by cyclicity. By Theorem~\ref{prop:core-exact-reduction}(viii), one reduction is exact iff the other is.
\end{remark}

\begin{corollary}\label{cor:paired-reduction}
Let \(K,Q\) have positive stationary laws and satisfy \(KJ=JQ^\top\). Put \(\bar J=U_XJU_Y^\top\).
\[
 \begin{aligned}
 K^*,Q^*\text{ lump strongly}&\ \Longrightarrow\ \bar K\bar J=\bar J\bar Q^\top,\\
 \text{both reductions exact}&\ \Longrightarrow\ K^tJ=R_X\bar K^t\bar J R_Y^\top\quad(t\ge1).
 \end{aligned}
\]
For the Gibbs pair \eqref{core-eq:conditionals}, let \(\bar{\mathcal D}\) be the density \eqref{core-eq:density} of \(\bar\mu\). Each of the following equivalent conditions makes \((\bar K,\bar Q)\) the Gibbs pair of \(\bar\mu\).
\begin{equation}\label{eq:core-leg-reconstruction}
 \text{both reductions exact}\iff \mathcal D=R_X\bar{\mathcal D}R_Y^\top\iff B=R_X\bar B U_Y\iff A=R_Y\bar A U_X .
\end{equation}
\end{corollary}
\begin{proof}
If \(K^*,Q^*\) lump strongly, then
\[
 \bar K\bar J\overset{\eqref{eq:invariant-start-density}}{=}U_XKJU_Y^\top
 =U_XJQ^\top U_Y^\top\overset{\eqref{eq:invariant-start-density}}{=}\bar J\bar Q^\top .
\]
This applies \cite[Theorem~2.18(i),(ii)]{GiardinaRedig} to \(K-I_X,Q-I_Y\) with links \(U_X,U_Y\).

Under exactness, \(P_YQ^t=Q^t\) by \eqref{eq:core-retract} for \(t\ge1\). Iterating \(KJ=JQ^\top\) gives
\[
 R_X\bar K^t\bar J R_Y^\top\overset{\eqref{eq:core-retract}}{=}K^tJP_Y^\top
 =J(P_YQ^t)^\top=K^tJ .
\]
By Theorem~\ref{prop:core-exact-reduction}(i) and \eqref{core-eq:density}, both Gibbs reductions are exact iff \(\mathcal D\) is constant on block pairs. For \(i=\rho_X(x),\ j=\rho_Y(y)\), use \eqref{eq:block-lift},
\[
 (U_X\mathcal D U_Y^\top)(i,j)=\bar{\mathcal D}(i,j)
 =\frac{\bar\mu(i,j)}{\bar\pi_X(i)\bar\pi_Y(j)}
 =\frac{(R_X\bar B U_Y)(x,y)}{\pi_Y(y)}
 =\frac{(R_Y\bar A U_X)(y,x)}{\pi_X(x)} .
\]
This gives \eqref{eq:core-leg-reconstruction}. Right multiplication by \(R_Y,R_X\) gives \(BR_Y=R_X\bar B,\ AR_X=R_Y\bar A\), hence both products by \eqref{eq:paired-lumping}.
\end{proof}
Under exact Gibbs reductions, lifting \(\bar J\) can change only \(J_0\) in Proposition~\ref{prop:classified-dualities}. The second implication at \(t=1\), applied to \(J\) and \(J^\top\), gives
\[
 K(J-P_XJP_Y^\top)=(J-P_XJP_Y^\top)Q^\top=0 .
\]
Thus the difference between \(J\) and the lift of \(\bar J\) disappears after one step of either chain, but need not vanish at time zero. For example, for independent fair bits with one block each, \(J=I\) gives \(P_XJP_Y^\top=K=Q=\mathbf1\mathbf1^\top/2\ne J\). Here \(\operatorname{rank}\mathcal D=1<2=\operatorname{rank}J\), so \(J\ne S\mathcal D\) for any \(S\).

\begin{remark}\label{rem:one-sided-pairs}
We can reduce one chain without changing its dual if and only if the reduction is exact. Indeed, \eqref{eq:block-posterior} and Theorem~\ref{prop:core-exact-reduction}(ii)--(iii) give
\begin{equation}\label{eq:one-sided-pairs}
 R_X^\top\mu\text{ induces }(\bar K,Q)\iff K=R_X\bar K U_X,\qquad \mu R_Y\text{ induces }(K,\bar Q)\iff Q=R_Y\bar Q U_Y .
\end{equation}
Under exactness on \(X\), both kernels factor through the block space \(I\) as \(K=R_X(\bar K U_X)\) and \(Q=(AR_X)(U_XB)\). Applying \eqref{core-eq:joint-rank} to \((K,Q)\) and \((\bar K,Q)\) gives \(\operatorname{rank}K=\operatorname{rank}Q=\operatorname{rank}\bar K\). If \(\bar K\) has full rank, neither kernel admits a stochastic factorization through fewer than \(|I|\) states, since a product through \(s\) states has rank at most \(s\).
\end{remark}

\Needspace{10\baselineskip}
Suppose \(L\) permutes a family of laws on \(X\). By Stein's theorem \cite[pp.~1271--1272]{MNOP} (see also \cite[p.~18]{DiaconisSuff}), a sufficient statistic \(\rho_X\) satisfying \(\rho_X(\ell x)=\ell\rho_X(x)\) induces a sufficient statistic \(Lx\mapsto L\rho_X(x)\) on the orbit space. Write \((K/L)(Lx,Lz):=K(x,Lz)\). Orbit lumping can preserve distances to stationarity from a particular start without being exact.
\begin{corollary}\label{cor:block-orbits}
Let a finite group \(L\) preserve \(K\) and its stationary law \(\pi_X>0\), and permute the blocks of an exact reduction.
\begin{enumerate}
\item[\rm(i)] Taking orbits before or after reduction gives the same chain,
\[
 \begin{matrix}
 X&\longrightarrow&I\\
 \downarrow&&\downarrow\\
 X/L&\longrightarrow&I/L
 \end{matrix}
 \qquad
 \begin{aligned}
 &\text{The vertical maps are strong lumpings.}\\
 &\text{The horizontal maps are exact.}
 \end{aligned}
\]
If \(\bar K\) has full rank, so does \(\bar K/L\), and the bottom reduction is the coarsest exact one.
\item[\rm(ii)] For \(t\ge1\) and \(1<p<\infty\), the following are equivalent.
\[
 \begin{aligned}
 &\text{The orbit projections preserve every \(\Delta\) from \(x\) and \(\rho_X(x)\) at time \(t\)}\\
 &\iff D^{Lx}_{K/L,p}(t)=D^x_{K,p}(t)
 \iff K^t(\ell x,\cdot)=K^t(x,\cdot)\quad(\ell\in L).
 \end{aligned}
\]
For normal \(K\), these conditions hold iff \(Lx\) lies in one block of the coarsest exact partition.
\end{enumerate}
\end{corollary}
\begin{proof}
(i) Since \(\rho_X(\ell x)=\ell\rho_X(x)\), \(L\) preserves \(\bar K,\bar\pi_X\). The vertical maps lump strongly \cite[Theorem~3.26]{Dual}. By \eqref{eq:core-retract} both paths send \(z\sim K(x,\cdot)\) to \(L\rho_X(z)\). For \(M=K,K^*\), \(L\)-invariance gives
\[
 \rho_X(z)=\ell\rho_X(x)\ \Longrightarrow\
 (M/L)(Lz,Ly)=M(z,Ly)\overset{\eqref{eq:exact-sides}}{=}M(\ell x,Ly)=(M/L)(Lx,Ly).
\]
Since \((K/L)^*=K^*/L\) by \eqref{eq:block-lift}, \eqref{eq:exact-sides} gives exactness. If \(\bar K\) is injective, so is its restriction \(\bar K/L\) to orbit-constant functions. Its distinct rows rule out further exact mergers.

(ii) By (i) and Theorem~\ref{prop:core-exact-reduction}(iv), both horizontal maps preserve \(\Delta\), so it suffices to test the left projection. Here equality in \eqref{eq:density-contraction} at \(\xi=K^t(x,\cdot),\ 1<p<\infty\) means
\[
 \frac{K^t(x,\ell^{-1}z)}{\pi_X(\ell^{-1}z)}=\frac{K^t(x,z)}{\pi_X(z)}
 \quad\iff\quad K^t(\ell x,z)=K^t(x,z)\qquad(\ell\in L,\ z\in X)
\]
by invariance. The density is then constant on orbits, giving every \(\Delta\) by Lemma~\ref{lem:lifted-starts}. For normal \(K\), apply the test \(P_XK^t=K^t\) of Theorem~\ref{prop:core-exact-reduction} to \(Lx\) and the remaining singletons.
\end{proof}
\subsection{The twisted Burnside process}\label{sec:weighted}
Let a finite group \(G\) act on a finite set \(X\). Diaconis and Zhong \cite[Section~4, before (4.1)]{DZ} give points and group elements positive weights \(v,w\). We allow \(v,w\ge0\). Write \(G_x=\{g:gx=x\},\ X_g=\{x:gx=x\}\) for stabilizers and fixed sets, \(W(x)=\sum_{g\in G_x}w(g),\ V(g)=\sum_{x\in X_g}v(x)\) for their weights. Give fixed pairs the law
\begin{equation}\label{eq:weighted-joint}
 \mu(x,g)=\frac{v(x)w(g)\ind_{\{gx=x\}}}{\mathcal Z},\qquad
 \mathcal Z=\sum_x v(x)W(x)=\sum_g w(g)V(g)>0 .
\end{equation}
The marginal supports are the \emph{active sets} \(X^+=\{x:v(x)W(x)>0\}\) and \(G^+=\{g:w(g)V(g)>0\}\). For positive weights, \(X^+=X,\ G^+=G^*=\{g:X_g\ne\varnothing\}\) as in \cite[Definition~3.1]{Dual}. On \(X^+\times G^+\), \eqref{core-eq:conditionals} with \(Y=G^+\) gives
\begin{equation}\label{eq:weighted-legs}
\begin{aligned}
 \pi_X(x)&=\frac{v(x)W(x)}{\mathcal Z},&\pi_Y(g)&=\frac{w(g)V(g)}{\mathcal Z},\\
 B(x,g)&=\frac{w(g)\ind_{\{gx=x\}}}{W(x)},&
 A(g,x)&=\frac{v(x)\ind_{\{gx=x\}}}{V(g)}.
\end{aligned}
\end{equation}
\(B\) samples a stabilizer element with weights \(w\), and \(A\) a fixed point with weights \(v\), as in \cite[Section~3.5.2]{Dual} for positive weights. Their row supports are \(G_x^+=G_x\cap\operatorname{supp}w\) and \(X_g^+=X_g\cap\operatorname{supp}v\).
Substituting \eqref{eq:weighted-legs} in \(K=BA,\ Q=AB\) and \eqref{core-eq:density} gives
\begin{equation}\label{eq:weighted-kernels}
\begin{gathered}
 K(x,x')=\frac{v(x')}{W(x)}\sum_{g\in G_x^+\cap G_{x'}^+}\frac{w(g)}{V(g)},\qquad
 Q(g,h)=\frac{w(h)}{V(g)}\sum_{x\in X_g^+\cap X_h^+}\frac{v(x)}{W(x)},\\
 \mathcal D(x,g)=\frac{\mathcal Z\ind_{\{gx=x\}}}{W(x)V(g)} .
\end{gathered}
\end{equation}

For \(H\le G\) and nonempty \(H\)-invariant \(D\subseteq X\), \eqref{eq:weighted-legs} at \(v=\ind_D,\ w=\ind_H\) gives the ordinary \(H\)-process on \(D\).

To realize any cover of a finite \(S\) by nonempty sets \(F\) with \(v(x),w_F>0\), adjoin a point of weight zero. In the enlarged symmetric group let \(g_F\) fix \(F\) and cycle its complement. Set \(w(g_F)=w_F\) and \(w=0\) elsewhere. Then \(X_{g_F}^+=F\). With \(v(F)=\sum_{x\in F}v(x)\), \eqref{eq:weighted-legs} gives
\begin{equation}\label{eq:fixed-sets}
 K(x,x')=\sum_{F\ni x}\frac{w_F}{\sum_{E\ni x}w_E}
                  \frac{v(x')\ind_{\{x'\in F\}}}{v(F)} .
\end{equation}
This is the hypergraph walk of \cite[Definition~3.1, (1)]{ChitraRaphael} on each component. Take \(\omega(F)=w_F\) and \(\gamma_F(x)=v(x)\) for \(x\in F\). For \(v=1\) see \cite[Section~4, (3)]{ZHS}.

Which Gibbs steps are twists? We need one representation in \eqref{core-eq:gibbs-pair} in which each conditional law normalizes the same weights \(v\) on its support.
\begin{proposition}\label{prop:lazy}
Let \(\pi P=\pi>0\) on a finite set \(S\). Then \((P,\pi)\) arises from a twisted Burnside process with active set \(S\) iff for some \(v>0\) and \(c_F\ge0\), \(\varnothing\ne F\subseteq S\),
\begin{equation}\label{eq:binary-factor}
 \pi(x)P(x,y)=v(x)v(y)\sum_{F\supseteq\{x,y\}}c_F\qquad(x,y\in S).
\end{equation}
With \(v=1\) and \(c_F=0\) for \(|F|>2\), this characterizes lazy reversible kernels, where laziness means \(P(x,x)\ge1/2\) for every \(x\).
\end{proposition}
\begin{proof}
Group \eqref{eq:weighted-kernels} by \(F=X_g^+\). For \(w_F:=\sum_{g:X_g^+=F}w(g)\), \eqref{eq:weighted-legs} gives
\[
 \pi_X(x)K(x,y)=v(x)v(y)\sum_{F\supseteq\{x,y\}}\frac{w_F}{\mathcal Z v(F)}.
\]
Conversely set \(w_F=c_Fv(F)\). Summing \eqref{eq:binary-factor} over \(y\) gives \(\pi(x)=v(x)\sum_{F\ni x}w_F>0\), so the sets with \(w_F>0\) cover \(S\). Dividing \eqref{eq:binary-factor} by \(\pi(x)\) gives \eqref{eq:fixed-sets}.

For \(v=1\) and only singletons and pairs, \eqref{eq:binary-factor} becomes
\[
 c_{\{x,y\}}=\pi(x)P(x,y)\quad(x\ne y),\qquad
 c_{\{x\}}=\pi(x)P(x,x)-\sum_{y\ne x}c_{\{x,y\}}=\pi(x)(2P(x,x)-1).
\]
The pair weights are well defined iff \(P\) is reversible, and the singleton weights are nonnegative iff \(P\) is lazy. See \cite[Lemma~3, (31)--(32)]{CCGP} for the construction.
\end{proof}

\Needspace{5\baselineskip}
Given the action and weights, which points and which group elements can we merge exactly? Parts (i) and (iii) extend \cite[Theorem~3.40 and Corollary~3.38]{Dual} to nonnegative weights.
\begin{proposition}[Stabilizers, fixed sets and orbits]\label{prop:weighted-reduction}
\leavevmode
\begin{enumerate}
\item[\rm(i)] The coarsest exact partitions for \(K,Q\) are minimal sufficient for the rows of \(A,B\), respectively. They group points by active stabilizer and group elements by active fixed set,
\begin{equation}\label{eq:support-criterion}
 B(x,\cdot)=B(x',\cdot)\iff G_x^+=G_{x'}^+,\qquad
 A(g,\cdot)=A(h,\cdot)\iff X_g^+=X_h^+ .
\end{equation}
\item[\rm(ii)] For the active incidence matrix \(N=(\ind_{\{gx=x\}})_{x\in X^+,\,g\in G^+}\), \(\operatorname{rank}K=\operatorname{rank}Q=\operatorname{rank}N=:r\). Each partition in (i) has between \(r\) and \(2^r-1\) blocks. Both bounds are sharp.
\item[\rm(iii)] If \(v\) is constant on orbits and \(w\) on conjugacy classes, then \(K,Q\) lump strongly to \(\bar K=\bar B\bar A\) on orbits and \(\bar Q=\bar A\bar B\) on conjugacy classes. One reduction is exact iff the other is.
\item[\rm(iv)] Under \textup{(iii)}, the coarsest exact reductions of \(\bar K,\bar Q\) group proportional rows and columns, respectively, of the fixed-pair counts for active \(O=Gx,\ D=g^G=\{hgh^{-1}:h\in G\}\),
\begin{equation}\label{eq:orbit-legs}
 \frac{\mathcal Z\bar\mu(O,D)}{v(x)w(g)}
 =\sum_{z\in O,\,h\in D}N(z,h)=|O|\,|G_x\cap D|=|D|\,|X_g\cap O|.
\end{equation}
\end{enumerate}
\end{proposition}
\begin{proof}
(i) By \eqref{eq:weighted-legs}, each row normalizes the same weights on its support. Apply Theorem~\ref{prop:core-exact-reduction}(i).

(ii) In \(\mathcal Z\mu=\diag(v)N\diag(w)\) both diagonal factors are invertible on the active sets. Thus \(\operatorname{rank}K=\operatorname{rank}Q\overset{\eqref{core-eq:joint-rank}}{=}\operatorname{rank}\mu=r\). Each row is nonzero and determined by \(r\) basis columns \cite[proofs of Claim~2.3 and Lemma~2.11]{RaoYehudayoff}, so \(r\le\#\{N(x,\cdot):x\in X^+\}\le2^r-1\). The column bound follows by applying the argument to \(N^\top\). For sharpness take \(N\) with all \(2^r-1\) nonzero binary rows of length \(r\). It contains \(I_r\), and its columns give a cover in \eqref{eq:fixed-sets}.

(iii) By \eqref{eq:weighted-joint}, \(\mu(hx,hgh^{-1})=\mu(x,g)\) for \(h\in G\). Thus \(G\) preserves \(K,\pi_X\), and \(BR_Y,AR_X\) are constant on orbits and classes, respectively. Remark~\ref{rem:paired-lumping} gives both assertions.

(iv) Summing \eqref{eq:weighted-joint} over \(O\times D\) in either order gives \eqref{eq:orbit-legs}. Theorem~\ref{prop:core-exact-reduction}(i) applies since positive row and column scalings preserve proportionality.
\end{proof}
Retain the assumptions of (iii). For \(w>0\), normalize each row in \eqref{eq:orbit-legs} by its identity entry \(|O|\). Every \(g\in G_x\) is active since \(V(g)\ge v(x)>0\). Thus orbits merge iff their stabilizers are \emph{almost conjugate}, i.e., meet each class in the same number of elements \cite[Definition~1.1]{Sutherland}.

By \eqref{eq:block-lift}, \(\bar\pi_X(O)=|O|\pi_X(x)\) and \(\bar\pi_Y(D)=|D|\pi_Y(g)\). With \(|O|=|G|/|G_x|\), the first extends \cite[Proposition~2, (4.2)]{DZ} to zero weights. At \(v=w=1\), \(\bar\pi_X(O)=|G|/\mathcal Z=1/|X/G|\) by Burnside's lemma \cite[(8)]{Dual}.

\begin{corollary}\label{cor:hierarchy}
For finite kernels with a specified positive stationary law,
\[
 \textnormal{lazy reversible}\subsetneq\textnormal{twisted Burnside}
 \subsetneq\textnormal{two-component Gibbs steps}\subsetneq\textnormal{reversible}.
\]
\end{corollary}
\begin{proof}
The inclusions follow from Proposition~\ref{prop:lazy}, \eqref{eq:weighted-joint} and \eqref{core-eq:reversibility}, respectively. On \(S=\{\pm1,\pm2\}\) with uniform law, the single set \(F=S\) with \(v=1\) in \eqref{eq:fixed-sets} gives the nonlazy twist \(U=\mathbf1\mathbf1^\top/4\).

For the remaining two inclusions, we seek a reversible \(P\) that is not Gibbs and whose square is not a twist. Indeed, \(P^2\) is Gibbs by \eqref{eq:even-gibbs}.

Put \(f(x)=x\) and \(P=U-ff^\top/20\). Since \(f^\top\mathbf1=0\) and \(f^\top f=10\),
\[
 P(x,y)=\frac{5-xy}{20}>0,\qquad
 P=P^\top,\qquad P\mathbf1=\mathbf1,\qquad Pf=-f/2 .
\]
Thus \(P\) is reversible but violates \eqref{eq:gibbs-quadratic}.

To rule out a twist for \(P^2\), observe that \(P^2f=f/4\) and \(\operatorname{rank}P^2\le\operatorname{rank}P\le2\). The first identity gives four distinct rows. Hence Theorem~\ref{prop:core-exact-reduction} and Proposition~\ref{prop:weighted-reduction}(ii) would give \(4\le 2^{\operatorname{rank}P^2}-1\le3\), a contradiction.
\end{proof}

\subsection{Block weights and mixing bounds}\label{sec:mixing-bounds}
For the ordinary Burnside process, a uniform stabilizer-preserving cover leaves the dual kernel unchanged \cite[Definition~3.42 and Theorem~3.44(b)]{Dual}. We replace fiber sizes by total point weights. Extend kernels by zero when comparing different supports. Fix \(w\) and write \(K_v,Q_v\) for the kernels in \eqref{eq:weighted-kernels} with point weights \(v\). Partition \(\{x:W(x)>0\}\) so \(G_x^+=H_E\) on each block \(E\). Put \(v(E)=\sum_{x\in E}v(x)\), \(W_E=\sum_{g\in H_E}w(g)\).
\begin{lemma}\label{lem:reweight}
Write \(\bar\mu_v\) for the law of \((E,g)\), \(\bar\pi_v\) for its block marginal. For \(v,v'\ge0,\ \mathcal Z_v,\mathcal Z_{v'}>0\),
\[
 \bar\mu_v=\bar\mu_{v'}\iff\bar\pi_v=\bar\pi_{v'}\iff\exists\,c>0\ \ \forall E,\quad v'(E)=c\,v(E).
\]
Redistribution within blocks therefore preserves \(\bar K_v,Q_v\). If \(w(e)>0\), \(\bar K_v=\bar K_{v'}\) is also equivalent. Only the lift depends on the relative weights \(v(z)/v(F)\) within each block \(F\). For active \(x\in E,\ z\in F\),
\begin{equation}\label{eq:weighted-lift}
 K_v^t(x,z)=\bar K_v^t(E,F)\frac{v(z)}{v(F)}\qquad(t\ge1).
\end{equation}
\end{lemma}
\begin{proof}
Sum \eqref{eq:weighted-joint} over \(E\), then over \(g\).
\[
 \bar\mu_v(E,g)=\frac{v(E)w(g)\ind_{\{g\in H_E\}}}{\mathcal Z_v},\qquad
 \bar\pi_v(E)=\frac{v(E)W_E}{\mathcal Z_v}.
\]
Since \(W_E>0\), either law determines \(v(E)/\mathcal Z_v\) and conversely. By \eqref{eq:support-criterion} and \eqref{eq:one-sided-pairs}, \(\bar\mu_v\) induces \((\bar K_v,Q_v)\). If \(w(e)>0\), the identity term in \eqref{eq:weighted-kernels} gives \(\bar K_v>0\) on active blocks, so \(\bar K_v\) determines \(\bar\pi_v\) by uniqueness. Since \(W=W_F\) on \(F\), \eqref{eq:block-lift} and \eqref{eq:weighted-legs} give \(U_X(F,z)=\pi_X(z)/\bar\pi_v(F)=v(z)/v(F)\). Thus \eqref{eq:core-retract} gives \eqref{eq:weighted-lift}.
\end{proof}

To bound mixing we use a common part of all transition rows. With \(0^0=1\), Rosenthal's minorization bound \cite[Proposition~2.4]{Dual} gives, for a law \(\nu\), integer \(\ell\ge1\), and \(0<d\le1\),
\begin{equation}\label{eq:minorization-tv}
 P^\ell(x,\cdot)\ge d\nu(\cdot)\quad\text{for all }x
 \quad\Longrightarrow\quad d_P(t)\le(1-d)^{\lfloor t/\ell\rfloor}.
\end{equation}
For \(\nu=\pi\) the hypothesis is \(s_P(\ell)\le1-d\). With \(j=\lfloor t/\ell\rfloor\), monotonicity and submultiplicativity \cite[Lemma~6.16 and Exercise~6.4(c,d)]{LP} give
\begin{equation}\label{eq:stationary-minorization}
 P^\ell\ge d\mathbf1\pi\quad\Longrightarrow\quad
 d_P(t)\le s_P(t)\le s_P(j\ell)\le s_P(\ell)^j\le(1-d)^j .
\end{equation}

We now derive two mixing bounds for the twisted Burnside process and its dual.
\begin{lemma}\label{lem:stationary-floor}
Suppose \(w(e)>0\). Both chains are irreducible and aperiodic, and
\begin{equation}\label{eq:identity-minorization}
 \max\{d_K(t),d_Q(t)\}\le(1-d_e)^t,\qquad
 d_e=\min_{x\in X^+}B(x,e)=\frac{w(e)}{\max_{x\in X^+}W(x)} .
\end{equation}
For \(w=1\), let \(d=\mathcal Z/(|G|V(e))\), the probability that a uniform \(g\) fixes an independent \(x\sim v/V(e)\).
\begin{equation}\label{eq:burnside-stationary}
 K\ge d\mathbf1\pi_X,\qquad s_Q(t+1)\le s_K(t)\le(1-d)^t\quad(t\ge0).
\end{equation}
\end{lemma}
\begin{proof}
The identity connects all active points, so the graph criterion after \eqref{core-eq:conditionals} applies. For any stochastic \(A,B\) and probability law \(\nu\),
\[
 B\ge d\mathbf1\nu\quad\Longrightarrow\quad
 K\ge d\mathbf1(\nu A),\qquad Q\ge d\mathbf1\nu .
\]
By \eqref{eq:weighted-legs}, take \(d=d_e\) and \(\nu=\delta_e\). Equation~\eqref{eq:minorization-tv} with \(\ell=1\) gives \eqref{eq:identity-minorization}.

For \(w=1\), \(W(x)=|G_x|\) and \(0<V(g)\le V(e)\) on the active sets. Extending Chen's argument \cite[Lemma~3 and proofs of Propositions~10--11, pp.~17--18]{Chen06}, we apply the subgroup product formula to \(L=G_x,\ H=G_y\),
\begin{equation}\label{eq:subgroup-product}
\begin{aligned}
 \frac{|L\cap H|}{|L|}&=\frac{|H|}{|LH|}\ge\frac{|H|}{|G|},\\
 \frac{K(x,y)}{d\pi_X(y)}
 &\overset{\eqref{eq:weighted-legs},\eqref{eq:weighted-kernels}}{=}
 \frac{|G|}{|G_x||G_y|}\sum_{g\in G_x\cap G_y}\frac{V(e)}{V(g)}
 \ge\frac{|G|\,|G_x\cap G_y|}{|G_x||G_y|}
 =\frac{|G|}{|G_xG_y|}\ge1 .
\end{aligned}
\end{equation}
Apply \eqref{eq:stationary-minorization} at \((P,\ell)=(K,1)\), then Proposition~\ref{prop:one-step-transfer} for separation.
\end{proof}
Bound \eqref{eq:identity-minorization} extends \cite[Lemma~3.22 and Theorem~3.23]{Dual}. At \(t=1\), \eqref{eq:burnside-stationary} gives \(Q^2\ge d\mathbf1\pi_Y\) as in \cite[Theorem~3.24 and Section~3.5.2, \((\delta,\nu)=(d,\pi_X)\)]{Dual}. At unit weights, Burnside's lemma gives \(d=\mathcal Z/(|G||X|)=|X/G|/|X|\), the reciprocal of the mean orbit size.
\section{The twisted Bose--Einstein chain}\label{sec:word-model}
Let \(S_n\) act on \([k]^n\) by \((gx)_r=x_{g^{-1}(r)}\), with \(n\ge1,\ k\ge2\). In \eqref{eq:weighted-joint}, Diaconis and Zhong \cite[Example~1, (4.14)--(4.16)]{DZ} take \(w(g)=\theta^{c(g)}\) and \(v(x)=\prod_{r=1}^n\gamma_{x_r}\), with positive parameters. Following Feng and Paguyo \cite[Section~1.2]{FP}, we take all \(\gamma_a=1\), retaining uniform cycle coloring. This gives the \emph{twisted Bose--Einstein chain} \(K_n=BA\) on words and its dual \(Q_n=AB\) on permutations. We first identify their stationary laws and coarsest exact reductions. We then study reversibility for more general cut-and-paste chains and characterize the Dirichlet recolorings that arise as twists of this action. Finally, we determine the ranks and exact reductions of the histogram and cycle-type chains.

\begingroup
\abovedisplayskip=5.5pt plus 2pt minus 2pt \belowdisplayskip=\abovedisplayskip
\subsection{Stationary laws and exact reductions}
Write \(\mathbf i(x)=(i_a(x))_{a=1}^k\) for the histogram, \(i_a(x)=|\{r:x_r=a\}|\), and \(\rise{a}{j}=\prod_{h=0}^{j-1}(a+h)\) for the rising factorial, \(\rise{a}{0}=1\).
Permute within colors to fix \(x\), and color the cycles to obtain a word fixed by \(g\). Thus by \cite[(5.1), (4.18)]{DZ} and \cite[Lemma~4.1(i) and proof of Proposition~4.2]{FP},
\begin{equation}\label{eq:cycle-index}
 \sum\nolimits_{\sigma\in S_m}\alpha^{c(\sigma)}=\rise{\alpha}{m},\qquad
 W(x)=\prod\nolimits_a\rise{\theta}{i_a(x)},\qquad V(g)=k^{c(g)},\qquad \mathcal Z=\rise{(k\theta)}n.
\end{equation}
Write \(\pi_n=\pi_X,\ \nu_n=\pi_Y\) for the stationary laws of \(K_n,Q_n\). By \eqref{eq:weighted-legs} and \eqref{eq:cycle-index},
\begin{equation}\label{eq:cycle-laws}
 \nu_n(g)=\frac{(k\theta)^{c(g)}}{\mathcal Z},\qquad
 A(g,x)=\frac{\ind_{\{gx=x\}}}{k^{c(g)}},\qquad
 B(x,g)=\frac{\theta^{c(g)}\ind_{\{gx=x\}}}{W(x)}.
\end{equation}
Thus \(\nu_n\) is Ewens\((k\theta)\). The kernel \(B\) draws independent Ewens\((\theta)\) permutations within the color classes \cite[after (4.16)]{DZ}, for example by the Chinese restaurant process \cite[Section~4.1]{Tavare}. The kernel \(A\) then colors the cycles independently and uniformly.

Constant words have \(G_x=S_n\), so \(\max_x W(x)\overset{\eqref{eq:cycle-index}}{=}\rise\theta n\). Since \(w(e)=\theta^n\), \eqref{eq:identity-minorization} gives
\[
 \max\{d_{K_n}(t),d_{Q_n}(t)\}\le(1-d_e)^t,\qquad
 d_e=\frac{\theta^n}{\rise\theta n}
 =\prod_{j=0}^{n-1}(1+j/\theta)^{-1}.
\]
At \(\theta=1\), we recover \cite[Theorem~5.17(a)]{Dual}. For fixed \(n\), \(d_e\uparrow1\) as \(\theta\to\infty\). Thus both one-step TV distances tend to zero uniformly in \(k\). Moreover, both TV mixing times are bounded uniformly over \(k\ge2\) and \(\theta\ge\theta_0>0\), ruling out TV cutoff at diverging times.

We can also generate one step of \(K_n\) by random recoloring, without first drawing a permutation. Feng and Paguyo \cite[Proposition~4.2, (9)--(10), \((K,\pi,P)=(K_n,\pi_n,Z)\)]{FP} give, for \(S\) with iid rows,
\begin{align}
 S_{a,\cdot}&\sim\Dir(\theta/k,\ldots,\theta/k),&
 K_n&=\E S^{\otimes n},\qquad S^{\otimes n}(x,y)=\prod\nolimits_i S_{x_i y_i},\label{eq:twisted-representation}\\
 Z&\sim\Dir(\theta,\ldots,\theta),&
 \pi_n(x)&=\E\prod\nolimits_a Z_a^{i_a(x)}=\frac{\prod_a\rise\theta{i_a(x)}}{\rise{(k\theta)}n}.\label{eq:stationary-mixture}
\end{align}
Given \(S\), coordinates change independently, \(a\to b\) with probability \(S_{ab}\). Given \(Z\), stationary colors are iid with law \(Z\). For iid draws given a \(\Dir(\alpha_1,\ldots,\alpha_k)\) vector, \(\alpha_a>0\), the P\'olya rule \cite[(1)--(2) and finite-case proof, (3)--(4), pp.~353--354]{BlackwellMacQueen73} gives
\begin{equation}\label{eq:polya}
 \mathbb P(\text{next color is }b\mid\text{first }r\text{ colors are }y)
 =\frac{\alpha_b+i_b(y)}{\sum_a\alpha_a+r}\qquad(y\in[k]^r,\ r\ge0).
\end{equation}
Each color \(b\) starts with weight \(\alpha_b\) and gains one unit whenever it is drawn. Here \(\alpha_b=\theta\) in \eqref{eq:stationary-mixture} and \(\alpha_b=\theta/k\) within a row in \eqref{eq:twisted-representation}.

As \(v=1\) and \(w\) is a class function, Proposition~\ref{prop:weighted-reduction}(iii) gives orbit chains \(\bar K_n,\bar Q_n\) on histograms \(\mathbf i(x)\) and cycle types \(\mathbf m(g)\), where \(m_j(g)\) counts \(j\)-cycles. By \eqref{eq:block-flow}, \cite[Proposition~4.6]{FP} and \cite[(1) and Section~4, parameter \(k\theta\)]{Tavare},
\begin{equation}\label{eq:stationary-laws}
\begin{array}{c|c|c}
\text{lumped state space}&\text{stationary law}&\text{probability mass}\\\hline
\mathbf i\in\mathbb Z_{\ge0}^k,\ \sum_a i_a=n&\text{Dirichlet--multinomial}&\displaystyle\frac{n!}{\rise{(k\theta)}n\prod_a i_a!}\prod_a\rise{\theta}{i_a}\\[7pt]
\mathbf m\in\mathbb Z_{\ge0}^n,\ \sum_j jm_j=n&\text{Ewens sampling formula }(k\theta)&\displaystyle\frac{n!}{\rise{(k\theta)}n\prod_j j^{m_j}m_j!}(k\theta)^{\sum_j m_j}
\end{array}
\end{equation}
\endgroup
At \(\theta=1\), \(\rise{1}{i_a}=i_a!\) in \eqref{eq:stationary-laws}, so the histogram is uniform \cite[Corollary~4.7, (14)]{FP}.

We now consider the stabilizer and fixed-set lumpings of Proposition~\ref{prop:weighted-reduction}(i). The \(S_k\)-orbit of a word \(x\) under color permutations consists of all words with the same \emph{equality pattern} \(\rho_X(x)\), the partition of \([n]\) into the nonempty color classes \(I_a(x)=\{j:x_j=a\}\) \cite[proof of Lemma~4.1]{Dual}. For \(g\in S_n\), let \(\rho_Y(g)\) be the partition of \([n]\) into its cycle supports. Write \(R_X,R_Y\) for the corresponding projection kernels and \(\mathcal P_{n,\le k}\) for the partitions of \([n]\) into at most \(k\) blocks.
\begin{corollary}\label{cor:ewens-quotients}
The projections \(R_X\) onto stabilizer classes and \(R_Y\) onto fixed-set classes give the coarsest exact reductions of \(K_n\) and \(Q_n\), respectively,
\begin{equation}\label{eq:ewens-split-color}
 \mathcal P_{n,\le k}\xrightarrow{\widehat B=U_XBR_Y}\mathcal P_{n,\le n}\xrightarrow{\widehat A=U_YAR_X}\mathcal P_{n,\le k},
 \qquad \widehat K_n=\widehat B\widehat A,\quad \widehat Q_n=\widehat A\widehat B,
\end{equation}
where \(\widehat B\) splits each block into the cycle supports of an independent Ewens\((\theta)\) permutation and \(\widehat A\) colors the resulting blocks independently and uniformly, then merges those of the same color. For the \(S_n\)-orbit chains and \(t\ge1,\ 1<p<\infty\),
\[
 D_{\bar K_n,p}^{\mathbf i(x)}(t)=D_{K_n,p}^{x}(t)\iff |\{x_1,\ldots,x_n\}|\in\{1,n\},\qquad D_{\bar Q_n,p}^{\mathbf m(g)}(t)=D_{Q_n,p}^{g}(t)\iff c(g)\in\{1,n\}.
\]
\end{corollary}
\begin{proof}
By \cite[proof of Lemma~4.1(i)--(ii)]{FP}, \(g\) fixes \(x\) iff \(x\) is constant on each cycle of \(g\). Taking \(g=(ij)\) gives \((ij)\in G_x\iff x_i=x_j\). Since \(k\ge2\), two positions lie in the same cycle of \(g\) iff they have the same color in every \(x\in X_g\). Writing \(S_I\) for the permutations of \(I\) fixing its complement, we obtain
\begin{equation}\label{eq:word-stabilizers}
 G_x=\prod_{I\in\rho_X(x)}S_I,\qquad G_x=G_y\iff\rho_X(x)=\rho_X(y),\qquad X_g=X_h\iff\rho_Y(g)=\rho_Y(h).
\end{equation}
Proposition~\ref{prop:weighted-reduction}(i) gives the coarsest exact reductions. Corollary~\ref{cor:paired-reduction} gives \eqref{eq:ewens-split-color}, and \eqref{eq:cycle-laws} gives the splitting and merging rules.

For \(h\in S_n\), \(\rho_X(hx)=h\rho_X(x)\) and \(\rho_Y(hgh^{-1})=h\rho_Y(g)\). Both chains are reversible, hence normal. By Corollary~\ref{cor:block-orbits}(ii), each \(L^p\) equality holds iff every \(h\in S_n\) preserves the corresponding partition. By transitivity on pairs, either all pairs share a block or none do.
\end{proof}

For these starts, Corollary~\ref{cor:block-orbits}(ii) also gives equality in TV. We conjecture the converse.
\begin{conjecture}\label{conj:orbit-tv}
For every \(t\ge1\),
\[
 d_{\bar K_n}^{\mathbf i(x)}(t)=d_{K_n}^{x}(t)\iff |\{x_1,\ldots,x_n\}|\in\{1,n\},\qquad d_{\bar Q_n}^{\mathbf m(g)}(t)=d_{Q_n}^{g}(t)\iff c(g)\in\{1,n\}.
\]
\end{conjecture}

Crane \cite[Proposition~6.1, (6.5), \(\alpha=\theta\)]{CranePaintbox} gives the transition probabilities of the equality-pattern chain \(\widehat K_n\) in \eqref{eq:ewens-split-color}. For this projection, Feng and Paguyo \cite[Corollary~1.3, (12), and Section~1.2]{FPGaussian} show that \(d_{\widehat K_n}^{\rho_X(x)}(t)=d_{K_n}^x(t)\) for every \(x\) and \(t\ge1\). Theorem~\ref{prop:core-exact-reduction}(iv) extends this identity to arbitrary initial laws for both exact reductions in \eqref{eq:ewens-split-color}. Maximizing over starting states gives
\[
 d_{\widehat K_n}(t)=d_{K_n}(t),\qquad d_{\widehat Q_n}(t)=d_{Q_n}(t)\qquad(t\ge1).
\]
For fixed \(k,\theta\), Feng and Paguyo \cite[Theorem~1.1, (8)--(9), and Corollary~1.4]{FPGaussian} establish the Gaussian profile for \(K_n\) at their times \(t_n(u)\). Since the profile is continuous and the \(\sqrt{\log n}\) window diverges, Remark~\ref{rem:cutoff-transfer} transfers it to \(Q_n\). Hence, with \(\Phi\) the standard normal distribution function,
\[
 d_{P_n}(t_n(u))\longrightarrow 1-\Phi(u)\qquad
 \bigl(P_n\in\{K_n,\widehat K_n,Q_n,\widehat Q_n\},\ u\in\mathbb R\bigr).
\]

\begin{remark}
By Feng and Paguyo \cite[Remark~5.2]{FP}, for coprime \(n,k\), each cyclic color orbit \(E\) contains a unique rational parking function \(u\in\mathrm{PF}_{n,k}\), characterized by \(u_{(i)}\le1+\lfloor(i-1)k/n\rfloor\) in increasing order. Let \(R_X\) project \(u+h\) onto \(u\), where \(h\in\mathbb Z/k\mathbb Z\) shifts all colors simultaneously. We extend both the ordinary dual identity \cite[Example~3.47, \(k=n+1\)]{Dual} and the Ewens factorization \cite[Theorem~5.1 and Remark~5.2]{FP} to arbitrary nonnegative permutation weights \(w\not\equiv0\). Indeed, for \(v_{\rm BE}\equiv1\) and \(v_{\rm PF}=\ind_{\mathrm{PF}_{n,k}}\),
\[
 G_{u+h}\overset{\eqref{eq:word-stabilizers}}{=}G_u,\qquad v_{\rm PF}(E)=1=v_{\rm BE}(E)/k .
\]
By Lemma~\ref{lem:reweight}, the block kernel is \(K_{\rm PF}\), and the two chains have a common dual \(Q_{\rm BE}=Q_{\rm PF}\). Thus the reduction is exact by Theorem~\ref{prop:core-exact-reduction}(ii)\(\Rightarrow\)(iii). On each active orbit, \(U_X\) chooses each shift with probability \(1/k\) by \eqref{eq:weighted-lift}. Thus under \(u+h\leftrightarrow(u,h)\) we obtain
\[
 K_{\rm BE}=R_XK_{\rm PF}U_X
 =K_{\rm PF}\otimes U_k,\qquad U_k(h,h')=1/k .
\]
\end{remark}

\subsection{Reversibility and exact reduction of cut-and-paste chains}
Allow any random stochastic matrix \(S\) in \(K_n=\E S^{\otimes n}\). Let \(R_X\) retain coordinates \(I=\{i_1<\cdots<i_m\}\). Each omitted coordinate contributes \(\sum_b S_{ab}=1\) in \cite[Proposition~3.3, (3.8), \(Q_1=S^\top\)]{CraneLalley}. Thus, by iteration,
\begin{equation}\label{eq:coordinate-restriction}
 (K_nR_X)(x,z)=\E\prod_{j=1}^m S_{x_{i_j}z_j}=K_m(x_I,z)=(R_XK_m)(x,z)
 \quad\Longrightarrow\quad K_n^tR_X=R_XK_m^t .
\end{equation}
Thus \(K_n\) lumps strongly to \(K_m\) on every \(m\)-subset of coordinates. Lin \cite[Definition~1.1]{Lin} calls this property \emph{super-lumping}. For the twist see \cite[Proposition~6.1 and Remark~6.2]{FP}.

By \cite[Section~4.2, before Proposition~4.4]{CraneLalley}, we can choose a random probability vector \(Z\) independent of \(S\) such that \(ZS\stackrel d=Z\). Then \(\pi_n=\E Z^{\otimes n}\) is stationary for \(K_n\) \cite[Proposition~5.1]{CraneLalley}. To define \(K_n^*\), we will work on the support of \(\pi_n\), which is closed under \(K_n\) since \(\pi_n(x)K_n(x,y)\le\pi_n(y)\).

Given \(Z,S\), draw \(n\) iid pairs of old and new colors with law \(T_{ab}:=Z_aS_{ab}\). Write \(F_n\) for the joint law of the two resulting words.
\begin{lemma}\label{lem:pair-table}
\textup{(i)} For every \(n\),
\begin{equation}\label{eq:joint-table}
 F_n=\diag(\pi_n)K_n=\E T^{\otimes n},\qquad F_n^\top=\diag(\pi_n)K_n^*=\E[(T^\top)^{\otimes n}].
\end{equation}
Reversibility and the Gibbs property each pass from \(K_n\) to \(K_m\) for \(m\le n\).

\textup{(ii)} The laws \(F_n\) at arbitrarily large lengths determine the law of \(T\). For two such families \((K_n)\) and \((\widetilde K_n)\) with common stationary laws \(\pi_n\) and respective tables \(T,\widetilde T\),
\[
 \widetilde K_n=K_n^*\quad\text{for every }n
 \iff \widetilde T\stackrel d=T^\top.
\]
\end{lemma}
\begin{proof}
(i) By conditional independence of the pairs and independence of \(Z,S\),
\[
 F_n(x,y)=\E\prod_{j=1}^n T_{x_jy_j}
 =\E\prod_{j=1}^n Z_{x_j}\,\E\prod_{j=1}^n S_{x_jy_j}=\pi_n(x)K_n(x,y).
\]
Time reversal interchanges the two words, giving the second identity in \eqref{eq:joint-table}.

Restricting both words to the same \(m\) coordinates gives \(F_m=R_X^\top F_nR_X\). Thus symmetry of \(F_n\) implies symmetry of \(F_m\), proving reversibility. If the two words are iid given a finite auxiliary variable, so are their restrictions. Hence the Gibbs property passes to \(K_m\) by Lemma~\ref{lem:gibbs-realization}(ii).

(ii) Apply the conditional strong law to pairs of colors, as in \cite[Section~1.2]{FPGaussian} for single colors,
\[
 \left(\frac1n\#\{j\le n:(x_j,y_j)=(a,b)\}\right)_{a,b}\longrightarrow T\qquad\text{a.s.}
\]
The law on the left is determined by \(F_n\). Taking \(n\to\infty\) through the given lengths therefore recovers the law of \(T\). Since the stationary laws agree,
\[
 \widetilde K_n=K_n^*\quad\forall n
 \overset{\eqref{eq:joint-table}}{\iff}
 \E\widetilde T^{\otimes n}=\E[(T^\top)^{\otimes n}]\quad\forall n
 \iff\widetilde T\stackrel d=T^\top.
\]
The last forward implication follows from the preceding limit, and the converse is immediate.
\end{proof}

Reversibility at every word length means \(T\stackrel d=T^\top\), as in \cite[(4.1)]{Lin} for \(Z=(1-b,b)\) and \((S_{12},S_{22})=(p,q)\). When can we choose the recoloring rows independently in both time directions?

Write \(K_n(\alpha)\) for the kernel with independent rows \(S_{a,\cdot}\sim\Dir(\alpha_{a,\cdot})\), \(\alpha_{ab}>0\). Put \(m_a=\sum_b\alpha_{ab}\) and \(d=\sum_a m_a\). Call \(\alpha\) \emph{balanced} if \(m_a=\sum_b\alpha_{ba}\) for every \(a\). For \(n\ge2\), the row at \(a^n\) determines \(p_{ac},m_a\), hence \(\alpha_{ac}=m_ap_{ac}\), since \eqref{eq:coordinate-restriction} and \eqref{eq:polya} give
\begin{equation}\label{eq:constant-pairs}
 p_{ac}:=K_1(a,c)=\frac{\alpha_{ac}}{m_a}\in(0,1),\qquad
 K_2(aa,cc)=p_{ac}\frac{\alpha_{ac}+1}{m_a+1}=p_{ac}^2+\frac{p_{ac}(1-p_{ac})}{m_a+1}.
\end{equation}

\begin{theorem}\label{prop:dirichlet-fixed}
Let \(n\ge2\) and \(K_1=\E S>0\) entrywise. Suppose \(S\) is not almost surely constant and some color can split, i.e., \(\E[S_{ab}S_{ac}]>0\) for some \(a,\ b\ne c\).

Then \(K_n,K_n^*\) both admit cut-and-paste representations with independent rows iff \(K_n=K_n(\alpha)\) for a positive balanced \(\alpha\). In that case \(\alpha=dF_1\) is unique and \(K_n^*=K_n(\alpha^\top)\). Both representations exist for arbitrarily large \(n\) iff \(S\) itself has independent \(\Dir(\alpha_{a,\cdot})\) rows for one such \(\alpha\).
\end{theorem}
\begin{proof}
For balanced \(\alpha\), \(\sum_a m_ap_{ab}=m_b\). Iterating \cite[Proposition~3(ii), (2), \(P=(p_{ab})\)]{LeJanLemaire} gives the stationary law of \(K_n(\alpha)\), unique by positivity. Multiply by Lin's transition probability \cite[Proposition~2.4, \(c_{a-1,b-1}=\alpha_{ab}\)]{Lin} to get
\begin{equation}\label{eq:dirichlet-pair-law}
 F_n(x,y)=\frac{\prod_a\rise{m_a}{i_a(x)}}{\rise d n}K_n(\alpha)(x,y)
 =\frac{\prod_{a,b}\rise{\alpha_{ab}}{N_{ab}(x,y)}}{\rise d n},\qquad
 N_{ab}(x,y)=|I_a(x)\cap I_b(y)|.
\end{equation}
Since \(\alpha,\alpha^\top\) have the same row sums, swapping \(x,y\) gives \(K_n^*=K_n(\alpha^\top)\). The same formula gives \(F_1=\alpha/d\), and \eqref{eq:constant-pairs} gives uniqueness.

Conversely, suppose both representations exist. We show that the last pair follows the P\'olya rule. Since \(\pi_1=\pi_1K_1>0\), \(\E T_{ab}=F_1(a,b)>0\) and \(F_n(a^n,b^n)=\E T_{ab}^n>0\). Write \(P_a(u),P_a^*(u)\) for the probabilities of an output prefix \(u\) from \(a^n\) under \(K_n,K_n^*\), with \(P_a(\varnothing)=P_a^*(\varnothing)=1\). Factoring over the independent rows gives
\[
 F_n(x,y)=\pi_n(x)\prod_a P_a(y_{I_a(x)})=\pi_n(y)\prod_b P_b^*(x_{I_b(y)}).
\]
Sum over the last pair to get both products for \(F_{n-1}\). For any prefix \((x,y)\) with \(F_{n-1}(x,y)>0\), division and \eqref{eq:joint-table} give the probability that the last pair is \(i=(a,b)\),
\[
 \frac{\pi_n(xa)}{\pi_{n-1}(x)}\frac{P_a(y_{I_a(x)}b)}{P_a(y_{I_a(x)})}
 =\frac{F_n(xa,yb)}{F_{n-1}(x,y)}=\E[T_i\mid x,y]
 =\frac{\pi_n(yb)}{\pi_{n-1}(y)}\frac{P_b^*(x_{I_b(y)}a)}{P_b^*(x_{I_b(y)})}.
\]
Fix \(a'\ne a,\ b'\ne b\). First set \(y_j=b'\) wherever \(x_j\ne a\), preserving the left side. Then set \(x_j=a'\) wherever the new \(y_j\ne b\), preserving the right side. Repeat the first step. All three prefixes have positive probability since \(P_c((b')^s)\ge P_c((b')^n)>0\) for \(s\le n\), and likewise for \(P_c^*\) with \(a'\). Only \(i\) and \((a',b')\) remain. By exchangeability the probability depends only on the count \(N_i=N_{ab}(x,y)\) of \(i\). Denote it by \(h_i(N_i)\).

This count condition alone suffices. For \(i\ne j\), conditioning on \(n-1\) copies of \(j\) in \eqref{eq:joint-table} gives
\[
 h_i(0)=\frac{\E[T_iT_j^{n-1}]}{\E T_j^{n-1}}>0
 \iff \E[T_iT_j]>0\iff h_j(0)>0.
\]
A split gives \(\E[T_{ab}T_{ac}]=\E[Z_a^2]\E[S_{ab}S_{ac}]>0\), so all \(h_i(0)>0\). If \(N_i>0\), then \(T_i>0\) almost surely and \(h_i(N_i)=\E[T_i\mid x,y]>0\). Thus any last pair is possible. By exchangeability we can change any one pair, so \(F_n>0\).

By \cite[Lemma~2.1, \(N=n-1,\ t=k^2>2\)]{Zabell}, \(h_i(s)=h_i(0)+\beta s\) with the same slope for every pair. Since \(\E[T_i\mid x,y]=h_i(N_i)\) and \(\E[N_i\mid T]=(n-1)T_i\),
\[
 \beta\operatorname{Var}N_i=\operatorname{Cov}(N_i,T_i)=(n-1)\operatorname{Var}T_i.
\]
If \(T\) were fixed, \(T=\E T>0\) would fix \(S_{ab}=T_{ab}/\sum_c T_{ac}\). Thus \(\operatorname{Var}T_i>0\) for some \(i\), so \(\beta>0\). As in \cite[(2.6)--(2.7) and the next display]{Zabell}, set \(\alpha_i=h_i(0)/\beta\). Then \(1=\sum_i h_i(N_i)=\beta(d+n-1)\) gives \(h_i(s)=(\alpha_i+s)/(d+n-1)\).

Let \(U\sim\Dir(\alpha)\). By \eqref{eq:polya} and exchangeability, \(F_n\) and \(\E U^{\otimes n}\) have the same conditional law of each pair given the others. These conditionals determine a positive joint law \cite[Lemma~9.1, p.~185]{Kelly}, so \(F_n=\E U^{\otimes n}\). Both margins of \(F_1=\alpha/d\) equal \(\pi_1\), so \(\alpha\) is balanced. Iterating \eqref{eq:polya} gives the joint law in \eqref{eq:dirichlet-pair-law}, hence \(K_n=K_n(\alpha)\).

If both representations exist for arbitrarily large \(n\), \eqref{eq:constant-pairs} fixes the same \(\alpha\) throughout. Thus Lemma~\ref{lem:pair-table}(ii) gives \(T\sim\Dir(\alpha)\). Its normalized rows are those of \(S\) and have the stated law \cite[Theorem~1 and Remark~1]{BobeckaWesolowski}. Conversely, these rows give \(K_n(\alpha)\) at every length.
\end{proof}

In Lin's \emph{weighted Burnside process} \cite[Example~2.3]{Lin}, independent Ewens\((m_a)\) permutations of the sets \(I_a(x)\) form \(g\). Each cycle of color \(a\) independently takes color \(b\) with probability \(p_{ab}\). When is \(K_n(\alpha)\) Gibbs, and when does \(g\) alone suffice as the auxiliary variable?

\begin{corollary}\label{cor:dirichlet-tests}
For \(n\ge2,\ \alpha>0\) entrywise and \(K_n=K_n(\alpha)\),
\[
 \begin{gathered}
 K_n\text{ reversible}\iff\alpha=\alpha^\top,\\
 K_n\text{ Gibbs}\iff\alpha\text{ completely positive},\\
 \text{Lin's update is a Gibbs step with auxiliary variable \(g\)}\iff\alpha=\alpha^\top,\quad\operatorname{rank}\alpha=1,\\
 K_n\text{ a twist for }S_n\curvearrowright[k]^n\iff\text{the equality pattern is exact}
 \iff \alpha\text{ constant}.
 \end{gathered}
\]
For balanced \(\alpha\) the respective tests are \(K_1\) reversible, \(K_1\) Gibbs, \(K_1=\mathbf1\pi_1\) and \(K_1=U_k\).

More generally, for independent rows and \(K_1>0\), reversibility at all lengths is equivalent to
\[
 \begin{cases}
 K_1\text{ reversible} &\text{if \(S\) is fixed or no color splits},\\
 S_{a,\cdot}\sim\Dir(\alpha_{a,\cdot}),\ \alpha=\alpha^\top &\text{otherwise}.
 \end{cases}
\]
\end{corollary}
\begin{proof}
Either Gibbs property implies reversibility by \eqref{core-eq:reversibility}. Reversibility gives independent rows in both directions, so Theorem~\ref{prop:dirichlet-fixed} and \eqref{eq:constant-pairs} force balance.

Assume balance. Then \(F_1=\alpha/d\) by \eqref{eq:dirichlet-pair-law}. Lemma~\ref{lem:pair-table}(i), detailed balance and Lemma~\ref{lem:gibbs-realization}(iii) give
\[
 \begin{aligned}
 K_n\text{ reversible}&\ \Longrightarrow\ K_1\text{ reversible}\iff\alpha=\alpha^\top,\\
 K_n\text{ Gibbs}&\ \Longrightarrow\ K_1\text{ Gibbs}\iff\alpha\text{ completely positive}.
 \end{aligned}
\]
Symmetry suffices for reversibility by \cite[Section~2.3, property~1]{LeJanLemaire}, \cite[Corollary~2.5]{Lin}.

For the Gibbs tests, let \(g\in G_x\cap G_y\) and write \(x_C,y_C\) for the colors on cycle \(C\). Multiplying the stationary mass in \eqref{eq:dirichlet-pair-law} by Lin's two probabilities gives
\[
 \mathbb P(x\to g\to y)=
 \frac{\prod_a\rise{m_a}{i_a(x)}}{\rise d n}
 \frac{\prod_C m_{x_C}}{\prod_a\rise{m_a}{i_a(x)}}\prod_C p_{x_Cy_C}
 =\frac{d^{c(g)}}{\rise d n}\prod_C F_1(x_C,y_C).
\]
Given \(g\), the cycle pairs are iid with law \(F_1\). Thus, by Lemma~\ref{lem:gibbs-realization}(ii), \(g\) alone suffices iff the two words are iid given \(g\), i.e., \(F_1=\pi_1^\top\pi_1\iff K_1=\mathbf1\pi_1\iff\operatorname{rank}\alpha=1\).

If \(K_1\) is Gibbs, \eqref{core-eq:gibbs-pair} gives \(F_1=\E[\eta^\top\eta]\) for a finite-valued random law \(\eta\). Use independent copies \(\eta_C\) on the cycles. Two independent draws from each \(\eta_C\) preserve the pair law and make the words iid given \(g,(\eta_C)_C\), as required by Lemma~\ref{lem:gibbs-realization}(ii).

The twist test requires no balance assumption. For every coordinate twist, the equality-pattern partition is exact by \eqref{eq:word-stabilizers} and \eqref{eq:support-criterion}. Under exactness, constant words have equal rows and proportional columns by \eqref{eq:core-density-reconstruction}. Thus \(\alpha\) has identical rows by \eqref{eq:constant-pairs}. For \(a\ne b\), the first \(n-1\) draws cancel,
\[
 \frac{K_n(a^n,c^n)}{K_n(a^{n-1}b,c^n)}
 \overset{\eqref{eq:polya}}{=}\frac{\alpha_{ac}+n-1}{(m_a+n-1)p_{bc}}
 =\frac{m_a+(n-1)/p_{ac}}{m_a+n-1}.
\]
Proportionality makes the ratio independent of \(c\), so \(p_{ac}=1/k\). Thus \(\alpha\) is constant, giving \eqref{eq:twisted-representation} at \(\theta=k\alpha_{11}\). Under balance, \(K_1=U_k\iff\alpha/d=U_k/k\).

Theorem~\ref{prop:dirichlet-fixed} and symmetry give the Dirichlet case. For fixed \(S\), \(K_n=K_1^{\otimes n}\) inherits detailed balance. If no color splits, \(K_n(x,b^n)=\prod_{a:I_a(x)\ne\varnothing}K_1(a,b)>0\). Thus the constant words form the unique closed class, with \(K_n(a^n,b^n)=K_1(a,b)\).
\end{proof}

\begin{remark}
Couple \(S_{a,\cdot}\sim\Dir(\theta_a/k,\ldots,\theta_a/k)\) arbitrarily. Then \(K_n>0\) and \(K_n(a^n,c^n)=\E S_{ac}^n\) is independent of \(c\) by symmetry. Thus the block of constant words has rank one. With singletons elsewhere, Theorem~\ref{prop:core-exact-reduction}(x) gives, for \(n\ge2\),
\[
 K_n\text{ Gibbs}\quad\Longrightarrow\quad K_n(a^n,\cdot)=K_n(c^n,\cdot)
 \overset{\eqref{eq:constant-pairs}}{\Longrightarrow}\theta_a=\theta_c .
\]
Thus the Gibbs property forces \(\theta_1=\cdots=\theta_k\), regardless of how the rows are coupled. For independent rows, equality also suffices by \eqref{eq:twisted-representation}.
\end{remark}

\begin{example}\label{ex:three-tests}
Let \(n\ge2\) and \(\alpha=\mathbf1\mathbf1^\top+(r-1)I_k\), with \(r>0\) on the diagonal and \(1\) elsewhere. By Corollary~\ref{cor:dirichlet-tests}, \(K_n(\alpha)\) is reversible for all \(r\) and a coordinate twist iff \(r=1\). Allowing other actions gives
\[
 K_n(\alpha)\text{ a twist for some action}\iff K_n(\alpha)\text{ Gibbs}\iff r\ge1 .
\]
Complete positivity requires \(r\ge1\) since \(\alpha|_{\mathbf1^\perp}=(r-1)I\). For \(r\ge1\) take \(\eta=\operatorname{Unif}(F)\) in the proof of Corollary~\ref{cor:dirichlet-tests},
\[
 \mathbb P(F=[k])=k^2/d,\qquad \mathbb P(F=\{a\})=(r-1)/d
 \quad\Longrightarrow\quad \E[\eta^\top\eta]=\alpha/d .
\]
Given \(g\) and the sets \(F_C\), the two words are iid uniform on \(E\), where
\[
 E=\{x:x|_C\text{ is constant with value in }F_C\ \forall C\},\qquad
 \pi_n(x)K_n(x,y)=\E\frac{\ind_E(x)\ind_E(y)}{|E|^2}.
\]
By Proposition~\ref{prop:lazy}, this is a twist with \(v=1\) and \(c_F=\mathbb P(E=F)/|F|^2\) in \eqref{eq:binary-factor}. For \(r>1\), however, \(\operatorname{rank}\alpha=k>1\), so the two words are dependent given \(g\) alone by Corollary~\ref{cor:dirichlet-tests}.
\end{example}

\subsection{Rank and the two orbit chains}
Can \(K_n\) or \(Q_n\) factor through fewer states than there are equality patterns? Let \(G=S_m\) act on \(X\), with \(w>0\) and nonzero \(v\ge0\). Write \(\widehat K_v\) for the stabilizer chain. For each stabilizer \(H\), put \(v_H=\sum_{x:G_x=H}v(x)\) and let \(B_H\) be the law proportional to \(w\) on \(H\). Assume
\begin{equation}\label{eq:orbit-product}
 H=\prod_{O\in[m]/H} S_O \qquad\text{for each stabilizer \(H\) with orbits \([m]/H\)}.
\end{equation}
\Needspace{12\baselineskip}
\begin{proposition}\label{prop:coordinate-rank}
Under \eqref{eq:orbit-product} the stabilizer quotient has full rank. Its size \(\#\{H:v_H>0\}=\operatorname{rank}K_v=\operatorname{rank}Q_v\) is the least intermediate size in a stochastic factorization of either kernel. For nonzero \(v,v'\ge0\),
\[
 \widehat K_v=\widehat K_{v'}\iff Q_v=Q_{v'}\iff Q_v(e,\cdot)=Q_{v'}(e,\cdot)
 \iff \exists\,c>0\ \ \forall H,\quad v'_H=cv_H .
\]

For \(S_n\curvearrowright[k]^n,\ v>0\),
\begin{equation}\label{eq:pattern-rank}
 \operatorname{rank}K_v=\operatorname{rank}Q_v
 =|\mathcal P_{n,\le k}|
 =\sum_{j=1}^{\min(k,n)}\left\{\!\begin{matrix}n\\j\end{matrix}\!\right\},
\end{equation}
where the summands are Stirling numbers of the second kind.
\end{proposition}
\begin{proof}
Choose \(g_H\in H\) with one cycle on each \(H\)-orbit. By \eqref{eq:orbit-product}, for every stabilizer \(J\),
\[
 B_J(g_H)>0\iff g_H\in J
 \iff\text{each \(H\)-orbit lies in a \(J\)-orbit}
 \iff H\subseteq J .
\]
Ordered by increasing subgroup size, \((B_J(g_H))_{J,H}\) is lower triangular with positive diagonal. Thus the \(B_H\) are linearly independent. By \eqref{eq:weighted-legs}, those with \(v_H>0\) are precisely the distinct rows of \(B\), extended by zero outside \(G^+\). Theorem~\ref{prop:core-exact-reduction} gives full rank and Remark~\ref{rem:one-sided-pairs} gives minimality.

Since \(e\) fixes all points, \(Q_v(e,\cdot)\overset{\eqref{eq:weighted-legs}}{=}\sum_H v_HB_H/\sum_H v_H\). By linear independence of the \(B_H\), this row uniquely determines each \(v_H/\sum_Jv_J\). Since \(w(e)>0\), Lemma~\ref{lem:reweight} makes proportionality of the masses equivalent to \(\widehat K_v=\widehat K_{v'}\) and sufficient for \(Q_v=Q_{v'}\).

For words, \eqref{eq:word-stabilizers} gives \eqref{eq:orbit-product}. Since \(v>0\), the active stabilizer classes are precisely the \(S_k\)-orbits by Corollary~\ref{cor:ewens-quotients}. Counting these orbits by \cite[Lemma~4.1, (15)]{Dual} gives \eqref{eq:pattern-rank}.
\end{proof}

We now use the full rank of the stabilizer chain \(\widehat K_v\) to identify the coarsest exact reduction of the orbit chain \(\bar K_v\).
\begin{corollary}\label{cor:sorting}
Assume \eqref{eq:orbit-product}, with \(v\) constant on orbits and \(w\) a positive class function. Let \(\lambda(x)\) be the integer partition of \(m\) formed by the sizes of the \(G_x\)-orbits on \([m]\). Then \(Gx\longmapsto\lambda(x)\) gives the coarsest exact reduction of \(\bar K_v\). It preserves \(\bar Q_v\), and
\[
 \operatorname{rank}\bar K_v=\operatorname{rank}\bar Q_v
 =\#\{\lambda(x):v(x)>0\},
\]
the minimum number of intermediate states in a stochastic factorization of either kernel.

For \(S_n\curvearrowright[k]^n\), this amounts to sorting the positive color counts in decreasing order. If \(v>0\), no two cycle types merge exactly, yet \(\bar Q_v\) is singular iff \(n>k\).
\end{corollary}
\begin{proof}
By \eqref{eq:orbit-product}, \(G_x\) and its orbit partition \([m]/G_x\) determine each other. Moreover,
\[
 G_{gx}=gG_xg^{-1}\implies [m]/G_{gx}=g([m]/G_x).
\]
Two set partitions lie in the same \(S_m\)-orbit iff their block sizes agree \cite[Section~2.1, p.~117]{AguiarOrellana}. Thus taking orbits of \(x\mapsto G_x\) gives \(Gx\mapsto\lambda(x)\). Since \(G\) preserves \(K_v,\pi_X\) by the proof of Proposition~\ref{prop:weighted-reduction}(iii), Corollary~\ref{cor:block-orbits}(i) applied to Proposition~\ref{prop:coordinate-rank} gives the coarsest exact reduction and full rank. Remark~\ref{rem:one-sided-pairs} gives dual preservation, both ranks and minimality.

For words, \(Gx\) is determined by the histogram \cite[Lemma~4.1(iii)]{FP}. By \eqref{eq:word-stabilizers}, the \(G_x\)-orbits are the nonempty color classes. For \(v>0\), their sizes give all partitions of \(n\) with at most \(k\) parts. Every permutation fixes \(1^n\), so all cycle types occur. Thus, by rank--nullity,
\[
 \dim\ker\bar Q_v=\#\{\lambda\vdash n:\lambda\text{ has more than }k\text{ parts}\},
\]
which is positive iff \(n>k\).

If the types of \(g,h\) merge exactly, Proposition~\ref{prop:weighted-reduction}(iv) and \eqref{eq:orbit-legs} give proportional vectors
\[
 (|X_g\cap O|)_O,\qquad (|X_h\cap O|)_O.
\]
Both have entry \(1\) at \(O=\{1^n\}\), so they agree. In particular, \(g,h\) fix equally many binary words of each histogram. Since a fixed word is constant on each cycle (proof of Corollary~\ref{cor:ewens-quotients}),
\[
 \prod_{j=1}^n(1+z^j)^{m_j(g)}
 =\sum_{x\in X_g\cap[2]^n}z^{i_1(x)}
 =\sum_{x\in X_h\cap[2]^n}z^{i_1(x)}
 =\prod_{j=1}^n(1+z^j)^{m_j(h)}.
\]
After canceling common factors, the smallest remaining \(j\) would give a \(z^j\) term on only one side. Thus \(g,h\) have the same cycle type.
\end{proof}

For the histogram chain, \(\lambda(x)\) is also minimal sufficient for \(\theta\) under \eqref{eq:stationary-laws}. Indeed, two histograms have a mass ratio independent of \(\theta\) iff their polynomials
\[
 \prod_a\rise{\theta}{i_a}=\prod_{r=0}^{n-1}(\theta+r)^{\#\{a:i_a>r\}}
\]
are proportional. The multiplicity of \(-r\) counts the parts of \(\lambda(x)\) exceeding \(r\), so this holds iff the sorted counts agree. For cycle types, the cycle count is sufficient \cite[(5), parameter \(k\theta\)]{Tavare} and minimal since distinct counts give distinct powers of \(k\theta\) in \eqref{eq:stationary-laws}. Yet \((3,1)\) and \((2,2)\) have two cycles each and cannot merge exactly by Corollary~\ref{cor:sorting}.

\begin{remark}[Value-permutation model]
When \(S_k\) permutes colors in \([k]^n\), the orbits correspond to equality patterns, which group positions of the same color. For a word \(x\) with \(j\) color classes, \(G_x\) fixes the \(j\) used colors and freely permutes the rest \cite[Lemma~4.1 and proof]{Dual}. Its orbit sizes on \([k]\) therefore determine \(j\), except that \(j=k-1\) and \(j=k\) both give \(k\) singletons. Thus, under the assumptions of Corollary~\ref{cor:sorting}, the coarsest exact reduction of the equality-pattern chain retains only \(\min\{j,k-1\}\), equivalently \(|G_x|=(k-j)!\).
\end{remark}
\section{The commuting chain}\label{sec:applications}
For conjugation with \(v=w\), one Gibbs step makes two moves of the commuting chain \(C\). To include odd times, we reduce \(C\) itself. We use the centralizer reduction to compare mixing and relaxation times, prove the uniform form of Rahmani's conjecture and obtain a sharp mixing bound for dihedral groups.

\subsection{Exact reduction by centralizers}
Let \(\mu\) be a symmetric law on \(X\times X\) with common marginal \(\pi>0\). By \eqref{core-eq:conditionals}--\eqref{core-eq:joint-factorization}, both conditional draws use the same reversible kernel \(C\), so \(A=B=C=C^*\) and \(K=Q=C^2\). Conversely, every reversible \(C\) arises this way from \(\mu=\diag(\pi)C\). Since \(C\) and \(C^t\) are self-adjoint, Theorem~\ref{prop:core-exact-reduction} applied to \(C\) at time \(t\) and to \(C^t\) at time \(1\) gives, for \(t\ge1\),
\[
 \text{exact for }C\iff P_X C^t=C^t\iff\text{exact for }C^t.
\]
Thus all positive powers have the same coarsest exact partition, given by equal rows of \(C\).

Let a finite group \(G\) act on itself with \(v=w\). By \eqref{eq:weighted-joint}, symmetry means \(y\cdot x=x\iff x\cdot y=y\) for \(x,y\in\operatorname{supp}w\). Under conjugation, \(G_x=X_x=C_G(x)=\{y\in G:xy=yx\}\), the centralizer of \(x\), so \(\mu\) is symmetric. Write \(w(D)=\sum_{y\in D}w(y)\). For \(w(x)>0\), let \(H_x=C_G(x)\cap\operatorname{supp}w\) be the active centralizer. By \eqref{eq:weighted-joint}--\eqref{eq:weighted-legs},
\[
 \mu(x,y)\propto w(x)w(y)\ind_{\{xy=yx\}},\qquad
 \pi(x)\propto w(x)w(H_x),\qquad C(x,y)=\frac{w(y)\ind_{\{y\in H_x\}}}{w(H_x)}.
\]
Let \(R\) send \(x\) to \(H_x\), with blocks \(\Gamma(H)=\{x:w(x)>0,\ H_x=H\}\). For a positive class function \(w\), conjugation preserves \(C\) and \(\pi\), so \(C\) lumps to \(\bar C=C/G\) on conjugacy classes \([x]=x^G\). Since \(\pi\) is constant on each class, Lemma~\ref{lem:lifted-starts}(ii) with \(\alpha=\delta_{[x]}\) gives \(d_C^{\operatorname{Unif}([x])}(t)=d_{\bar C}^{[x]}(t)\) for \(t\ge0\). At unit weights, \(\bar C\) is symmetric \cite[Proposition~1]{DT} and the equality for \(t\ge1\) recovers Rahmani's TV identity \cite[Theorem~B.2]{Rahmani22}. When does class projection preserve every \(\Delta\) from \(x\) itself?

\Needspace{9\baselineskip}
\begin{corollary}\label{cor:centralizer-reduction}\leavevmode
\begin{enumerate}
\item[\rm(i)] The coarsest exact reduction \(\widehat C=UCR\) has stationary law \(\widehat\pi=\pi R\) and
\begin{equation}\label{eq:centralizer-lift}
 \widehat C(H,J)=\frac{w(H\cap\Gamma(J))}{w(H)},\qquad
 U(H,x)=\frac{w(x)R(x,H)}{w(\Gamma(H))}.
\end{equation}
For \(t\ge1\), \(d_C(t)=d_{\widehat C}(t)\) and \(s_C(t)=s_{\widehat C}(t)\).
\item[\rm(ii)] For positive class functions \(v,w\), two classes \([x],[y]\) merge in the coarsest exact reduction of \(\bar K,\bar Q\) iff \(C_G(x),C_G(y)\) are almost conjugate. This includes \(\bar C\) when \(v=w\).
\item[\rm(iii)] For \(v=w>0\) constant on classes and \(t\ge1\), class projection satisfies
\[
 \text{every \(\Delta\) preserved from \(x\)}
 \iff \chi^2_{[x]}(\bar C,t)=\chi^2_x(C,t)
 \iff C_G(x)\trianglelefteq G .
\]
\end{enumerate}
\end{corollary}
\begin{proof}
(i) By \eqref{eq:support-criterion}, \(C(x,\cdot)=C(y,\cdot)\iff H_x=H_y\). Summing over \(\Gamma(J)\) and conditioning \(\pi\) on \(\Gamma(H)\) give \eqref{eq:centralizer-lift}. For TV and separation, maximize the equality in Theorem~\ref{prop:core-exact-reduction}(iv) over starting states.

(ii) For \(\bar K\), apply the criterion following Proposition~\ref{prop:weighted-reduction} with \(G_x=C_G(x)\). Since \eqref{eq:orbit-legs} counts commuting pairs, its matrix is symmetric, so Proposition~\ref{prop:weighted-reduction}(iv) gives the same criterion for \(\bar Q\). For \(v=w\), Proposition~\ref{prop:weighted-reduction}(iii) gives \(\bar K=\bar Q=\bar C^2\), with the same exact partitions as \(\bar C\).

(iii) Since \(H_{gxg^{-1}}=gH_xg^{-1}\), conjugation permutes the blocks in (i). By Corollary~\ref{cor:block-orbits}(ii) with \(p=2\), both conditions are equivalent to \([x]\subseteq\Gamma(H_x)\), i.e., \(C_G(x)\trianglelefteq G\).
\end{proof}
For \(v=w\) as in (iii), part (i) gives that class projection is exact iff all centralizers are normal, equivalently iff any two conjugate elements commute \cite[Lemma~1]{ACNS}.

\subsection{Spectral gaps and mixing times}
Take unit weights throughout. The state \(G\) of \(\widehat C\) represents the center \(Z=\Gamma(G)\). Let \(d=\mathcal Z/|G|^2\) be the probability that two independent uniform elements commute. For every finite group, \eqref{eq:burnside-stationary} at \(K=C^2\) and \eqref{eq:stationary-minorization} give
\[
 C^2\ge d\mathbf1\pi,\qquad \widehat C^2\overset{\eqref{eq:core-retract}}{=}UC^2R\ge d\mathbf1\widehat\pi,\qquad
 d_C(t)\le s_C(t)\le(1-d)^{\lfloor t/2\rfloor}.
\]

Suppose henceforth that \(G\) is nonabelian. Fix a largest proper centralizer \(H\) and put
\[
 a=[H:Z],\qquad m=[G:H],\qquad \alpha=\widehat\pi(H),\qquad \lambda=1-1/a.
\]
Order the eigenvalues as \(1=\lambda_1(C)>\lambda_2(C)\ge\cdots\) and let \(\gamma=1-\max_{i\ge2}|\lambda_i(C)|\) be the absolute gap. Rahmani's bound \cite[proof of Theorem~2.2, (1)]{Rahmani22} gives \(C^2(x,y)\ge1/(a|G|)\). For \(x\in\Gamma(I)\), summing over \(\Gamma(J)\) gives
\[
 \widehat C^2(I,J)=C^2(x,\Gamma(J))\ge\frac{|\Gamma(J)|}{a|G|}\overset{\eqref{eq:centralizer-lift}}{=}\frac{\widehat C(G,J)}a.
\]
We improve this bound by \(\lambda/a\) when \(J=G\).

\begin{proposition}\label{cor:centralizer-gap}
For \(t\ge1\),
\begin{gather}
 \widehat C^2\ge\frac{\mathbf1}{a}\big(\widehat C(G,\cdot)+\lambda\delta_G\big),\qquad
 d_C(t)\le\lambda^{2\lfloor t/2\rfloor},\label{eq:center-density}\\
 \frac1a\le\gamma\le1-\lambda_2(C)\le\frac{1-\widehat C(H,H)}{1-\alpha}
 =\frac{1-|\Gamma(H)|/|H|}{1-\alpha}.\notag
\end{gather}
\end{proposition}
\begin{proof}
For \(J=C_G(x)\ne G\), \(xZ\subseteq\Gamma(J)\subseteq J\), so
\[
 \widehat C(J,J)\overset{\eqref{eq:centralizer-lift}}{=}\frac{|\Gamma(J)|}{|J|}
 \ge\frac{|Z|}{|J|}=\widehat C(J,G)\ge\frac1a.
\]
Thus only the \((G,G)\) entry of \(M=\widehat C-\mathbf1\delta_G/a\) can be negative. The diagonal of \(M^2\) is nonnegative, and for \(I\ne J\),
\[
 M^2(I,J)\ge M(I,J)\big(M(I,I)+M(J,J)\big)\ge0
\]
since \(M(G,G)\ge-1/a\). As \(M\mathbf1=\lambda\mathbf1\),
\[
 \widehat C^2-M^2=(\widehat C-M)\widehat C+M(\widehat C-M)=\frac{\mathbf1}{a}\bigl(\widehat C(G,\cdot)+\lambda\delta_G\bigr).
\]
The common term has mass \((1+\lambda)/a=1-\lambda^2\). Use \eqref{eq:minorization-tv} with \(\ell=2\), \(\nu=(\widehat C(G,\cdot)+\lambda\delta_G)/(1+\lambda)\), and \(d_C(t)=d_{\widehat C}(t)\) by Corollary~\ref{cor:centralizer-reduction}(i).

Since \(C=C^*\) and \(C^2>0\), \cite[Corollary~12.7]{LP} gives \(1-\gamma=\lim_{t\to\infty}d_C(2t)^{1/(2t)}\overset{\eqref{eq:center-density}}{\le}\lambda\). For \(f=\ind_{\Gamma(H)}\), \(Cf(x)=\widehat C(H,H)\) on \(\Gamma(H)\). Hence \cite[Remark~13.8]{LP} gives
\[
 1-\lambda_2(C)\le\frac{\langle f,(I-C)f\rangle_\pi}{\operatorname{Var}_\pi f}
 =\frac{\alpha(1-\widehat C(H,H))}{\alpha(1-\alpha)}.\qedhere
\]
\end{proof}

In a CA group every proper centralizer is abelian \cite[remark after Definition~1]{Rahmani22}. Suppose only that \(H\) is abelian. For \(y\in H\setminus Z\), \(H\subseteq C_G(y)\ne G\), so maximality gives \(C_G(y)=H\). Thus \(\Gamma(H)=H\setminus Z\), and \eqref{eq:centralizer-lift} and \eqref{eq:weighted-legs} give
\begin{equation}\label{eq:centralizer-mass}
 \widehat C(H,\cdot)=\lambda\delta_H+a^{-1}\delta_G,\qquad
 \frac{\alpha}{\pi(Z)}=\frac{(|H|-|Z|)|H|}{|Z||G|}=\frac{a-1}{m}.
\end{equation}
For \(x\notin H\), no element of \(H\setminus Z\) commutes with \(x\), so \(J=C_G(x)\) satisfies
\begin{equation}\label{eq:hit-center}
 J\cap H=Z,\qquad \widehat C(J,G)=\frac{|Z|}{|J|}=\frac{|J\cap H|}{|J|}\overset{\eqref{eq:subgroup-product}}{\ge}\frac1m.
\end{equation}

Rahmani \cite[Conjecture~5.1]{Rahmani22} asks whether bounded mixing times on CA groups are characterized by a spectral gap that does not tend to zero. We prove the uniform version, with the gap bounded away from zero, assuming only that \(H\) is abelian.
\begin{theorem}\label{thm:uniform-commuting}
Suppose a largest proper centralizer \(H\) is abelian. Put \(L=a(1-\alpha)\). For \(0<\varepsilon<1/2\), the TV mixing time \(T=t_{\rm mix,C}(\varepsilon)=T_{C,1}^{\max}(2\varepsilon)\) satisfies
\begin{gather*}
 \tfrac12\min\{a,m\}\le L\le\min\{a,m^2\},\qquad L\le(1-\lambda_2(C))^{-1}\le\gamma^{-1}=O(L),\\
 (\gamma^{-1}-1)\log\frac1{2\varepsilon}\le T=O\big(L\log(1/\varepsilon)\big).
\end{gather*}
Thus \(T\asymp_\varepsilon\gamma^{-1}\asymp L\). For any family of such groups and fixed \(\varepsilon\),
\[
 \sup_G T<\infty\iff\inf_G\gamma>0\iff\inf_G(1-\lambda_2(C))>0
 \iff\sup_G\min\{a,m\}<\infty.
\]
\end{theorem}
\begin{proof}
Proposition~\ref{cor:centralizer-gap} and \eqref{eq:centralizer-mass} give \(\gamma\le1-\lambda_2(C)\le1/L\). As \(\Gamma(H)=H\setminus Z\), we have \(1-\alpha=\pi(Z)+\pi(G\setminus H)\). Since \(\pi(x)\propto|C_G(x)|\) and \([C_G(x):Z]\le m\) off \(H\) by \eqref{eq:hit-center},
\begin{equation}\label{eq:outside-mass}
 1\le\frac{(a-1)(1-\alpha)}{m\alpha}
 \overset{\eqref{eq:centralizer-mass}}{=}\frac{1-\alpha}{\pi(Z)}
 =1+\frac1{|G|}\sum_{x\notin H}[C_G(x):Z]\le1+m(1-1/m)=m .
\end{equation}
Thus \(m\alpha\le(a-1)(1-\alpha)\le m^2\alpha\), so
\[
 \tfrac12\min\{a,m\}\le\max\{m\alpha,a(1-\alpha)\}\le L
 \le\min\{a,1-\alpha+m^2\alpha\}\le\min\{a,m^2\}.
\]

Take \(\ell=2\lceil3L\rceil\). We show that \(d_C(j\ell)\le(2/3)^j\) for every \(j\ge1\). If \(\lambda^\ell\le2/3\), this follows from \eqref{eq:center-density} since \(\ell\) is even. Otherwise
\[
 2/3<\lambda^\ell\le e^{-\ell/a}\le e^{-6(1-\alpha)}
 \quad\Longrightarrow\quad \alpha>2/3.
\]
We now show that \(\widehat C^\ell(J,H)>1/3\) for every \(J\) by bounding the time to reach \(H\). For \(\widehat C\), let \(h(J)=\E_J\tau_H\) be the mean hitting time of \(H\), finite since \(\widehat C^2>0\). Conditioning on the first step gives \(h-\widehat C h=1\) off \(H\). Since \(h(H)=0\), stationarity gives
\[
 0=\widehat\pi(h-\widehat C h)=1-\alpha-\alpha(\widehat C h)(H)\overset{\eqref{eq:centralizer-mass}}{=}1-\alpha-\alpha h(G)/a
 \quad\Longrightarrow\quad h(G)=L/\alpha .
\]
Put \(h_*=\max_J h(J)\). From \(J\ne G,H\), the next state is \(G\) with probability at least \(1/m\) by \eqref{eq:hit-center}. Hence \(h(J)\le1+h(G)/m+(1-1/m)h_*\), also true at \(G,H\). Taking the maximum and using \(m\alpha\le L\) gives
\[
 h_*\le m+h(G)\le 2L/\alpha<3L\le\ell/2.
\]
Given \(\tau_H=r\le\ell\), the probability of staying at \(H\) until time \(\ell\) is \(\lambda^{\ell-r}\ge\lambda^\ell\) by \eqref{eq:centralizer-mass}. Thus Markov's inequality gives
\[
 \widehat C^\ell(J,H)\ge\mathbb P_J(\tau_H\le\ell)\lambda^\ell
 \ge(1-h_*/\ell)\lambda^\ell>1/3.
\]
Now \eqref{eq:minorization-tv} with \(\nu=\delta_H\) and Corollary~\ref{cor:centralizer-reduction}(i) give \(d_C(j\ell)\le(2/3)^j\) in this case as well.

Taking \(j=\lceil\log_{3/2}(1/\varepsilon)\rceil\) gives \(T\le j\ell\). The lower bound follows from \cite[Proposition~1.4]{Rahmani22} since \(C=C^*\) and \(C^2>0\). As \(d_C(0)\ge1/2\), \(T\ge1\), so
\[
 L\le\gamma^{-1}\le1+\frac{T}{\log(1/(2\varepsilon))}\lesssim_\varepsilon T\lesssim_\varepsilon L .
\]
The bounds on \(L\) give the equivalences.
\end{proof}
If \(T=t_{\rm mix,C}(1/4)\to\infty\), Theorem~\ref{thm:uniform-commuting} gives \(\gamma T=O(1)\). This rules out pre-cutoff in TV or separation, since either requires \(\gamma T\to\infty\) \cite[Definition~3.1 and Fact~3.2]{HLP}.

\Needspace{10\baselineskip}
For \(\mathrm{GL}(2,q)\) with \(q\) odd and \(\mathrm{PSL}(2,q)\) with \(q\ge4\) even, Rahmani \cite[after Theorems~4.3--4.4]{Rahmani22} found the eigenvalue \(q/(q+1)\) and conjectured that no nontrivial eigenvalue has larger modulus. Proposition~\ref{cor:centralizer-gap} and \eqref{eq:centralizer-mass} settle both conjectures.
\begin{corollary}\label{cor:matrix-gap}
For \(\mathrm{GL}(2,q)\) with \(q\ge3\) a prime power and \(\mathrm{PSL}(2,q)\) with \(q\ge4\) a power of two, the largest nontrivial eigenvalue in modulus is \(q/(q+1)\). Moreover, for either family and every \(u>0\), \(d_C(\lfloor uq\rfloor)\longrightarrow e^{-u}\) as \(q\to\infty\).
\end{corollary}
\begin{proof}
Dividing the centralizer orders in \cite[proofs of Propositions~2.6 and~2.5]{DuttaNath} by \(|Z|\) (respectively \(q-1\) and \(1\)) gives \(a=q+1\) in both groups. There are \(\binom q2\ge2\) largest proper centralizers, all abelian. For two of them, \(H_1,H_2\),
\[
 (\delta_{H_1}-\delta_{H_2})\widehat C\overset{\eqref{eq:centralizer-mass}}{=}\lambda(\delta_{H_1}-\delta_{H_2}),\qquad
 \lambda=1-1/(q+1)=q/(q+1).
\]
Theorem~\ref{prop:core-exact-reduction}(vii) transfers this eigenvalue to \(C\), attaining the bound in Proposition~\ref{cor:centralizer-gap}.

By \eqref{eq:centralizer-mass}, the \(\binom q2\) largest proper centralizers have equal stationary masses. Since \(\widehat C^t(H,H)\ge \widehat C(H,H)^t=\lambda^t\),
\[
 \lambda^t-\binom q2^{-1}\le \widehat C^t(H,H)-\alpha\le d_C(t)
 \overset{\eqref{eq:center-density}}{\le}\lambda^{2\lfloor t/2\rfloor}.
\]
For \(t=\lfloor uq\rfloor\), both bounds tend to \(e^{-u}\) since \(\lambda^q=(1+1/q)^{-q}\to e^{-1}\).
\end{proof}

For the dihedral group \(D_{2n}\) of order \(2n\), Rahmani proved bounded mixing on conjugacy classes \cite[Theorems~4.5.3--4.5.4]{RahmaniThesis} and conjectured it on elements \cite[Section~5, before Conjecture~5.1]{Rahmani22}.
\begin{proposition}\label{prop:dihedral-mixing}
Let \(H\) be an abelian subgroup of index two and \(a=[H:Z]\). For the Fibonacci numbers \(F_0=0,F_1=1,F_{t+2}=F_{t+1}+F_t\) and \(t\ge0\),
\[
 \frac{F_{t+2}}{2^t}-\frac4{a+3}\le d_{\bar C}(t)\le d_C(t)\le\frac{F_{t+2}}{2^t}.
\]
Thus both distances converge to \(F_{t+2}/2^t\) uniformly in \(t\) as \(a\to\infty\). Both TV mixing times at \(1/4\) are at most eight, with equality for all sufficiently large \(a\). This applies to \(D_{2n}\) with \(n\ge3\) and \(a=n/\gcd(n,2)\).
\end{proposition}
\begin{proof}
Since \(H\) has index two, it is normal. By \cite[proof of Theorem~2.3, \(p=2\)]{Baishya}, \(H\) is a centralizer and \([C_G(x):Z]=2\) off \(H\). Thus \(H\) is a largest proper centralizer and \(m=2\), so
\[
 \frac{(a-1)(1-\alpha)}{2\alpha}\overset{\eqref{eq:outside-mass}}{=}1+\frac{2|G\setminus H|}{|G|}=2
 \quad\Longrightarrow\quad \alpha=\frac{a-1}{a+3}.
\]
Let \(\nu\) be the law of \(C_G(x)\) for uniform \(x\in G\setminus H\). By \eqref{eq:centralizer-lift}, from \(I\) we draw \(y\) uniformly from \(I\) and move to \(C_G(y)\). Splitting \(G=H\sqcup(G\setminus H)\) and \(J=C_G(x)=Z\sqcup xZ\) into equal halves gives the following rule with an independent fair coin at each step.
\[
\begin{array}{c|cc}
 \text{Current state}&\text{Heads}&\text{Tails}\\\hline
 H&\widehat C(H,\cdot)&\widehat C(H,\cdot)\\
 G&\widehat C(H,\cdot)&\nu\\
 J\ne G,H&\delta_G&\delta_J
\end{array}
\]
One head puts the chain in \(\{G,H\}\), and a second gives law \(\widehat C(H,\cdot)\). Given any toss sequence containing consecutive heads, a fixed start and a stationary start thus give the same final law. Averaging over the toss sequences and applying Corollary~\ref{cor:centralizer-reduction}(i) gives, for \(t\ge1\),
\[
 d_C(t)=d_{\widehat C}(t)\le p_t:=\mathbb P(\text{no consecutive heads in \(t\) tosses})=F_{t+2}/2^t.
\]
The initial counts are \(1,2\). For \(t\ge2\), each admissible string ends in a tail or in a tail followed by a head, giving the Fibonacci recurrence.

Conversely, starting from \(J=C_G(x)\ne G,H\), the first visit to \(H\) requires consecutive heads, first to \(G\) and then to \(H\). Since \(H\trianglelefteq G\), we can test the union of conjugacy classes \(\Gamma(H)=H\setminus Z\) from \([x]\), giving
\[
 d_{\bar C}(t)\ge\pi(H\setminus Z)-C^t(x,H\setminus Z)=\alpha-\widehat C^t(J,H)\ge\alpha-(1-p_t)=p_t-\frac4{a+3}.
\]
Class projection gives \(d_{\bar C}(t)\le d_C(t)\), and \(p_0=1\). The threshold follows from \(p_8=55/256<1/4<34/128=p_7\). For \(D_{2n}\), take \(H\) to be the rotations. Reflections invert a generator of order \(n\ge3\), so \(Z\) consists of the \(\gcd(n,2)\) self-inverse rotations.
\end{proof}

The uniform gap condition is essential. For \(D_{2n}\), Theorem~\ref{thm:uniform-commuting} with \(m=2\) gives \(\inf_n\gamma>0\). For \(\mathrm{GL}(2,q)\), Corollary~\ref{cor:matrix-gap} gives \(\gamma=1/(q+1)\). Alternating the families as \(n,q\to\infty\) gives unbounded mixing times although the gaps do not tend to zero.

For prime \(n\), Diaconis and Howes \cite[Section~4.2, p.~17]{DHparts} obtain a linear lower bound for the commuting chain on cycle types of \(S_n\). The same order holds as a lower bound for every \(n\ge2\). By Bertrand's postulate, choose a prime \(n/2<p\le n\). Let \(A\) consist of the partitions containing \(p\). Replacing \(p\) by \(p\) ones injects \(A\) into \(A^c\), so \(\bar\pi(A)\le1/2\) by uniformity on cycle types. By \cite[(12)]{DHparts}, the unique \(p\)-cycle is replaced by a uniform power of itself, remaining a \(p\)-cycle with probability \(1-1/p\). Thus, starting in \(A\),
\[
 d_C(t)\ge d_{\bar C}(t)\ge(1-1/p)^t-\tfrac12\ge\tfrac12-t/p.
\]
Thus \(t_{\rm mix,C}(1/4)\ge p/4>n/8\). We conjecture a matching linear upper bound.
\begin{conjecture}\label{conj:commuting-symmetric}
For the commuting chain on \(S_n\), \(t_{\rm mix,C}(1/4)=O(n)\).
\end{conjecture}

\end{document}